\documentclass[reqno,11pt]{amsart}
\usepackage[margin=1in]{geometry}
\usepackage{amsmath,amssymb,amsthm,mathtools}
\usepackage{microtype,enumitem,needspace}
\usepackage[hidelinks]{hyperref}
\usepackage[capitalise,nameinlink,noabbrev]{cleveref}
\allowdisplaybreaks
\numberwithin{equation}{section}
\newtheorem{theorem}{Theorem}[section]
\newtheorem{lemma}[theorem]{Lemma}
\newtheorem{proposition}[theorem]{Proposition}
\newtheorem{corollary}[theorem]{Corollary}
\newtheorem*{claim}{Claim}
\theoremstyle{definition}
\newtheorem{question}[theorem]{Question}
\crefname{question}{Question}{Questions}
\Crefname{question}{Question}{Questions}
\crefname{appendix}{Appendix}{Appendices}
\Crefname{appendix}{Appendix}{Appendices}
\newcommand{\E}{\mathbb E}
\newcommand{\Prb}{\mathbb P}
\newcommand{\eps}{\varepsilon}
\newcommand{\cA}{\mathcal A}
\newcommand{\cB}{\mathcal B}
\newcommand{\cC}{\mathcal C}
\newcommand{\disjunion}{\mathbin{\dot\cup}}
\title{Factors of Independent Transversals in Locally Sparse Multipartite Graphs}
\thanks{Research partially supported by NSF grant DMS-2300346 and Simons travel support SFI-MPS-TSM-00025377.}
\author{Yantao Tang}
\address{Department of Mathematics and Statistics, Georgia State University, Atlanta, GA 30303}
\email{ytang26@gsu.edu}
\author{Yi Zhao}
\address{Department of Mathematics and Statistics, Georgia State University, Atlanta, GA 30303}
\email{yzhao6@gsu.edu}
\date{}
\hypersetup{
  pdftitle={Factors of Independent Transversals in Locally Sparse Multipartite Graphs},
  pdfauthor={Yantao Tang and Yi Zhao},
  pdfkeywords={Independent transversals, strong coloring, spread distributions, Hajnal–Szemerédi theorem, local degree}
}
\begin{document}
\begin{abstract}
Let $G$ be a $k$-partite graph with parts of size $n$.
An independent transversal of $G$ is an independent set meeting each
part in exactly one vertex. Fix $0<\eps<1$ and suppose that $G$ has
maximum degree at most $(1-\eps)n$ and every vertex has at most
$\gamma n$ neighbors in any one part, where $\gamma>0$ is sufficiently
small in terms of $\eps$. Loh and Sudakov proved that $G$ contains an
independent transversal. We prove their conjecture that, for sufficiently
large $n$, $G$ contains $n$ pairwise disjoint independent transversals.
The maximum degree condition is asymptotically best possible.
We further show that there exists an $(A_\eps/n)$-spread distribution
on partitions of $V(G)$ into $n$ labelled independent transversals,
where $A_\eps$ depends only on $\eps$. Consequently, $G$ has at least
$(n!)^{k-1}\exp(-O_\eps(kn))$ unlabelled factors.
We also obtain applications to modified Fischer's conjecture,
correspondence packing and rainbow matchings.
\end{abstract}
\maketitle

\subsection*{AI Declaration}
The authors have been working on the conjecture of Loh and Sudakov and
related problems since Spring 2025.
After many rounds of conversations with ChatGPT 5.6, they obtained a proof
of the conjecture by the nibble method in July 2026.
They have thoroughly revised the content since then and take full responsibility for
the manuscript.

In December 2026, Zhang~\cite{Zhang2026} posted an independent and different proof of
the Loh-Sudakov conjecture on arXiv, acknowledging the use of GPT-6.2 Astra.
His result replaces the maximum degree condition in the conjecture with an Ore-type condition. 

\section{Introduction}\label{sec:introduction}

Let $G$ be a $k$-partite graph with parts $V_1,\ldots,V_k$.
An \emph{independent transversal} (IT) of $G$ is an independent set
containing exactly one vertex from each part.
When all parts have size $n$, an \emph{IT-factor} is a partition of
$V(G)$ into $n$ ITs. Equivalently, an IT-factor is a proper
$n$-coloring of $G$ in which every color occurs exactly once in each part.
The problem of finding an IT goes back to Bollob\'as, Erd\H{o}s, and
Szemer\'edi~\cite{BollobasErdosSzemeredi1975}.
Alon's Local Lemma argument gives an IT when every part has size at
least $2\mathrm e\Delta(G)$~\cite{Alon1988}.
Haxell proved that $2\Delta(G)$ suffices~\cite{Haxell2001}.
This is best possible in general~\cite{Jin1992,SzaboTardos2006}, but the
extremal examples have vertices with many neighbors in one part.
To exclude this obstruction, define the \emph{local degree} by
$\ell(G)=\max_{v\in V(G),\,i\in[k]}|N_G(v)\cap V_i|$.
Loh and Sudakov proved the following theorem; variants using bounds on
the average of $d_G(v)$ over each part were subsequently obtained
in~\cite{GlockSudakov2022,KangKelly2022}.

\begin{theorem}[Loh--Sudakov~{\cite[Theorem~1.1]{LohSudakov2007}}]\label[theorem]{thm:LS}
For every $0<\delta<1$, there is $\lambda=\lambda(\delta)>0$ such that every
multipartite graph $H$ with common part size $N\ge1$,
$\Delta(H)\le(1-\delta)N$, and $\ell(H)\le\lambda N$ has an IT.
\end{theorem}

Loh and Sudakov~\cite[Section~6]{LohSudakov2007} conjectured that the same
asymptotic conditions guarantee an IT-factor.
For graphs of maximum degree $\Delta$ and local degree $o(\Delta)$,
they obtained an IT-factor when the common part size is at least
$(2+o(1))\Delta$.
One cannot simply apply their IT theorem repeatedly.
Deleting an IT reduces each part size by one, but need not reduce the
maximum degree.

For parts of size $n$, write the degree conditions in \cref{thm:LS}
as $\Delta(G)\le(1-\eps)n$ and $\ell(G)\le\gamma n$.
Chakraborti and Tran~\cite{CT2025} proved an approximate version of
this conjecture.
A natural difficulty in completing an approximate packing is that the
uncovered vertices may induce a graph with no IT. In particular, even a packing
of $n-1$ disjoint ITs need not extend to an IT-factor.

In this paper we prove the conjecture of Loh and Sudakov.

\begin{theorem}\label[theorem]{thm:main}
For every $0<\eps<1$, there are $\gamma>0$ and $n_0$ such that the
following holds for all integers $k\ge1$ and $n\ge n_0$.
Every $k$-partite graph $G$ with parts of size $n$,
$\Delta(G)\le(1-\eps)n$, and $\ell(G)\le\gamma n$ has an IT-factor.
\end{theorem}

The coefficient $1$ cannot be increased, even when $\ell(G)=1$.
Take $n$ disjoint copies of $K_{n+1}$, and form $n+1$ parts by taking one
vertex from each clique.  Each part has size $n$, and the maximum degree
is $n$.  Every transversal has two vertices in the same clique, so this
graph has no IT.

Having established the existence of an IT-factor, it is natural to ask
how many such factors there are and how uniformly they can be distributed.
A \emph{labelled IT-factor} is a proper coloring $c:V(G)\to[n]$ that
restricts to a bijection on each part.
By randomly labelling the ITs of a fixed factor, we can ensure that
every vertex receives each label with probability $1/n$. However, two
vertices in the same IT always receive the same label. Our next theorem
gives simultaneous control over the labels of any number of distinct
vertices.

\begin{theorem}\label[theorem]{thm:spread}
For every $0<\eps<1$, there are $\gamma,A_\eps>0$ and an integer $n_0$
with the following property.
Let $G$ have $k\ge2$ parts of size $n\ge n_0$,
$\Delta(G)\le(1-\eps)n$, and $\ell(G)\le\gamma n$.
There is a distribution on labelled IT-factors $c$ such that
\begin{equation}
 \Prb\bigl(c(v_j)=a_j\text{ for all }j\in[t]\bigr)
 \le (A_\eps/n)^t
 \label{eq:factor-spread}
\end{equation}
for every $t\ge1$, all distinct vertices $v_1,\ldots,v_t\in V(G)$, and all
$a_1,\ldots,a_t\in[n]$.
\end{theorem}

We call such a distribution $(A_\eps/n)$-\emph{spread}. As a
consequence, we obtain bounds on the number $F(G)$ of unlabelled
IT-factors of $G$. More precisely, there exists a constant $C_\eps$
such that
\[
 (n!)^{k-1}e^{-C_\eps kn}\le F(G)\le(n!)^{k-1}.
\]
The edgeless graph has exactly $(n!)^{k-1}$ IT-factors.
Thus our bound gives the correct leading term for the logarithm of
the number of IT-factors, uniformly in the number of parts.
We prove these bounds in \cref{sec:counting}.

\subsection*{Applications}
We give three applications of \cref{thm:main}, concerning factor
thresholds in multipartite graphs, multipartite clique factors and
correspondence packing.

For integers $k\ge2$ and $n,d\ge1$, a \emph{$[k,n,d]$-graph}~\cite{Yuster2021}
has $k$ parts
of size $n$, with maximum degree at most $d$ between each pair of parts.
Thus $\ell(G)\le d$ and $\Delta(G)\le d(k-1)$.
Let $f_d(k)$ be the least integer $n_0$ such that every $[k,n,d]$-graph
has an IT-factor whenever $n\ge n_0$.
For $d=1$, MacKeigan~\cite{MacKeigan2021} proved $f_1(k)\le2k-2$;
Yuster~\cite{Yuster2021} improved the coefficient to $1.78$ for large $k$.
Our theorem determines the leading term uniformly in $d$.

\begin{corollary}\label[corollary]{cor:fixed-local}
For every $\eta>0$, there is $k_0=k_0(\eta)$ such that every
$[k,n,d]$-graph has an IT-factor when $k\ge k_0$, $d\ge1$, and
$n\ge(1+\eta)d(k-1)$.
Moreover,
\[
 kd\le f_d(k)\le(1+\eta)d(k-1)
 \qquad(k\ge k_0,\ d\ge1).
\]
In particular, $f_d(k)=(1+o(1))kd$ as $k\to\infty$, uniformly in $d$.
\end{corollary}

For the lower bound above, we give explicit examples in
\cref{prop:fixed-lower}.  When $kd$ is odd, they give the stronger bound
$f_d(k)\ge kd+1$.

Taking complements between parts relates IT-factors to multipartite
clique factors.
For a $k$-partite graph $G$ with $k\ge2$ and parts of size $n$, define
its \emph{partite minimum degree} by
$\delta^*(G)=\min_{j\in[k],\,v\in V(G)\setminus V_j}d_G(v,V_j)$.
A $K_k$-factor is a partition of $V(G)$ into copies of $K_k$.
Fischer~\cite{Fischer1999} conjectured that
$\delta^*(G)\ge(1-1/k)n$ guarantees a $K_k$-factor.
Catlin's constructions give exceptions when $k$ is odd~\cite{Catlin1980},
and K\"uhn and Osthus~\cite{KuhnOsthus2009} proposed a modified conjecture
with these exceptions.
The following theorem establishes the asymptotic degree threshold for
fixed $k$.

\begin{theorem}[Keevash--Mycroft~{\cite[Theorem~1.2]{KeevashMycroftGeometric2015}};
Lo--Markstr\"om~{\cite[Theorem~1.3]{LoMarkstrom2013}}]
\label[theorem]{thm:fixed-k-HS}
For every integer $k\ge2$ and every $c>0$, there is $N=N(k,c)$ such that
every $k$-partite graph $G$ with common part size $n\ge N$ and
\[
 \delta^*(G)\ge\left(1-\frac1k+c\right)n
\]
has a $K_k$-factor.
\end{theorem}

Keevash and Mycroft~\cite[Theorem~1.1]{KeevashMycroft2015} subsequently
proved the modified conjecture at the exact degree threshold, for
each fixed $k$ and sufficiently large $n$.
Chakraborti and Tran~\cite[Theorem~1.6]{CT2025} obtained an almost-perfect
$K_k$-packing for sufficiently large $n$, with no restriction on $k$.
We obtain a $K_k$-factor for sufficiently large $n$, with a threshold
independent of $k$.

\begin{corollary}\label[corollary]{cor:multipartite-HS}
For every $0<\eps<1$, there is $n_0=n_0(\eps)$ such that every
$k$-partite graph $G$ with $k\ge2$, common part size $n\ge n_0$, and
\[
 \delta^*(G)\ge\left(1-\frac{1-\eps}{k}\right)n
\]
has a $K_k$-factor.
\end{corollary}

An \emph{$n$-fold correspondence cover} of a graph $G$ has a part $V_v$
of size $n$ for each $v\in V(G)$.
Between $V_u$ and $V_v$ there is a matching if $uv\in E(G)$, and no
edge otherwise.  Its ITs are correspondence colorings, and an
IT-factor packs $n$ such colorings.
Every correspondence cover has local degree at most $1$.
The correspondence packing number $\chi_c^*(G)$ is the least positive
integer $n$ for which every $n$-fold correspondence cover of $G$ has an
IT-factor.
The list packing number $\chi_\ell^*(G)$ is the least positive integer
$n$ such that every assignment of $n$-element color lists $L(v)$,
$v\in V(G)$, admits proper colorings $c_1,\ldots,c_n$ satisfying
$\{c_1(v),\ldots,c_n(v)\}=L(v)$ for every $v\in V(G)$;
see~\cite{CambieEtAl2024}.
The following consequence concerns the maximum degree of the cover,
which may be smaller than the maximum degree of $G$.
The first assertion of \cref{cor:colouring-packing} settles a conjecture
of Cambie, Cames van Batenburg, Davies, and Kang~\cite[Conjecture~13]{CambieEtAl2024}.

\begin{corollary}\label[corollary]{cor:colouring-packing}
For every $\eta>0$, there is $D_0$ such that each $n$-fold
correspondence cover of maximum degree at most $D$ has an IT-factor
whenever $D\ge D_0$ and $n\ge(1+\eta)D$.
Consequently, the list and correspondence packing numbers satisfy
\[
 \chi_\ell^*(G)\le\chi_c^*(G)\le(1+o(1))\Delta(G)
 \qquad\text{as }\Delta(G)\to\infty.
\]
\end{corollary}

For each integer $s\ge2$, we give degree conditions for partitioning
the vertices of a multipartite graph into $(s-1)$-colorable transversals.
We also give sufficient conditions for partitioning the edges of a
properly edge-colored graph into full rainbow matchings.
The latter result extends to hypergraphs of bounded rank
(see \cref{sec:applications}).

\subsection*{Proof overview}
We first prove \cref{thm:main} when the local degree is bounded by a
constant (\cref{thm:bounded-local}). We adapt the nibble method used by Chakraborti and
Tran~\cite{CT2025} to construct $n-t$ disjoint ITs, where $t$ is small
compared with $\eps n$, and then insert uncovered vertices to these ITs
by \emph{switching} vertices. A random partition
reduces the general case to this one and also yields \cref{thm:spread}.
Let us first describe the switching procedure because it determines what we need from
the approximate packing.

We partition the uncovered vertices into $t$
not necessarily independent transversals, called \emph{layers}. 
For each uncovered vertex $x$, we find an existing IT $T$ such that $\{x\}\cup T\setminus \{x'\}$ is an IT, where the  \emph{displaced} vertex $x'\in T$ lies in the same part of $x$. Our goal is, for each layer, switching its $k$ vertices with $k$ vertices in the existing ITs such that the $k$ displaced vertices form a new IT. There are two potential conflicts in this process: two vertices inserted to the same existing may be adjacent; two displaced vertices may be adjacent. We represent both types of conflicts by edges in an auxiliary $k$-partite graph on the vertices of the existing ITs and apply \cref{thm:LS} to find an IT in the auxiliary graph, which corresponds to an IT in the original graph.
We formalize this procedure in our switching lemma (\cref{lem:switching}).

%Each uncovered vertex $x$ can enter at least $m-d_G(x)\ge\eps n-t$ of
%the original ITs. Yet the possible displaced vertices in a layer may be
%concentrated in a single neighborhood, making the maximum degree of
%the auxiliary graph too large for \cref{thm:LS} to apply. We restrict
%each uncovered vertex to a random list of $Q$ possible displaced
%vertices. To control how often each vertex appears, we reserve a small
%set in each part before constructing the packing. For each set we
%maintain a bipartite \emph{compatibility graph} between its vertices
%and the labels of the packed ITs. An edge $xa$ allows $x$ to enter the
%IT with label $a$. Each reserved vertex samples $Q$ neighboring labels
%uniformly and lists the corresponding vertices in its part. Measuring
%degrees as fractions of the opposite class, we require the upper bound
%at labels to be at most $1+\eps/20$ times the lower bound at reserved
%vertices. Thus a uniformly chosen reserved vertex in a given part
%selects any fixed label with probability at most $(1+\eps/20)Q/m$. The
%few other uncovered vertices sample from all their available labels.
%When we form the layers uniformly at random, each previously covered
%vertex appears in a given layer's lists with probability at most
%$(1+\eps/4)Q/n$. Hence the expected number of neighbors of any vertex
%in these lists is at most $(1+\eps/4)Q\Delta(G)/n\le(1-\eps/2)Q$.
%Concentration and the Local Lemma give the required bounds for all
%layers simultaneously.

We adapt the parallel nibble process of Chakraborti and Tran~\cite{CT2025}
to construct an IT-packing satisfying the hypotheses of \cref{lem:switching}.
Their theorem guarantees that few vertices remain uncovered in each part.
For the purpose of switching, we also need to control which ITs these vertices can enter.
Our idea is to choose most of these vertices before the nibble process starts,
so that we can control their choices as the ITs grow.
We reserve a small set of vertices in each part and construct the IT
packing in a sequence of rounds on the remaining vertices.
The key is to ensure that each reserved vertex has many choices for
switching and that these choices are not concentrated on a few ITs.
%For each part, we record these choices in a bipartite
%\emph{compatibility graph} between its reserved vertices and the labels
%of the packed ITs. An edge $xa$ means that $x$ can be inserted into
%the IT with label $a$. The two requirements above translate into a
%lower bound on the degrees at reserved vertices and an upper bound on
%the degrees at labels.
%In each round we grow many disjoint partial ITs simultaneously.
%As the partial ITs grow, some reserved vertices may lose some of their
%choices. We therefore keep track of the degrees on both sides of each
%compatibility graph throughout the round.
%We complete each round's partial ITs while preserving most choices at each reserved vertex. 
%Keeping the maximum degree among uncovered vertices small also limits conflicts between insertions. 
When few vertices outside the reserved sets remain uncovered, we apply
\cref{lem:switching}.

Finally, we partition each part at random into subparts of prescribed
sizes bounded in terms of $\eps$. For each $j$ in a fixed set $\Lambda$, we take the $j$th
subpart from each of $V_1,\ldots,V_k$. These $k$ subparts have equal
size and induce a graph $G_j$ with bounded local degree and a fixed gap
between maximum degree and part size. By \cref{thm:bounded-local},
each $G_j$ has an IT-factor. Together these factors form an IT-factor
of $G$. All the randomness needed for \cref{thm:spread} comes from
this partition. By \cref{thm:partition}, any $t$ distinct vertices fall
in prescribed subparts with probability at most $(A_\eps/n)^t$.
We divide the $n$ labels in advance into sets of the prescribed sizes.
We use the $j$th set to label an arbitrary IT-factor of $G_j$.
Since a vertex's label determines its subpart, the same probability
bound holds for prescribed labels.

\subsection*{Notation and organization}
All graphs are finite and simple, and all logarithms are natural.
A \emph{transversal} contains exactly one vertex from each part.
For a positive integer $m$, write $[m]=\{1,\ldots,m\}$.
We use $d_G(v,X)=|N_G(v)\cap X|$, $d_G(v)=|N_G(v)|$, and
$N_G(X)=\bigcup_{x\in X}N_G(x)$.
Subscripts are omitted when the graph is clear.
For an induced subgraph $H$ of a graph with parts $V_i$, put
$V_i(H)=V_i\cap V(H)$.
We write $G-X=G[V(G)\setminus X]$.
The notation $a=b\pm c$ means $|a-b|\le c$.
For integers $0\le a\le m$, let $(m)_a=m(m-1)\cdots(m-a+1)$;
set $(m)_0=1$ and $(m)_a=0$ for $a>m$.
Unless another limit is indicated, asymptotic notation refers to the
relevant part size tending to infinity, with all stated constants fixed.
All set sizes and numbers of steps are integers.

\Cref{sec:tools} collects the tools used in the proof.
\Cref{sec:switching} proves that an approximate IT-factor can be completed
by vertex switches. \Cref{sec:bounded} constructs the approximate IT-factor and proves
\cref{thm:main} under bounded local degrees.
\Cref{sec:partitions} deduces \cref{thm:main,thm:spread} from a vertex partition lemma.
Applications and concluding remarks appear in \cref{sec:applications,sec:concluding}.
The proofs of the nibble iteration lemma and the partition lemma appear in \cref{app:nibble,app:partition}, respectively.

\section{Preliminaries}\label{sec:tools}

\subsection*{Concentration inequalities}
We use the hypergeometric version of the Chernoff bound for the uniform
partitions in \cref{app:partition}.

\begin{lemma}[Bernstein's inequality~\cite{BoucheronLugosiMassart2013}]
\label[lemma]{lem:bernstein}
Let $L>0$ and let $X_1,\ldots,X_m$ be independent random variables
satisfying $|X_j-\E X_j|\le L$ almost surely for every $j\in[m]$.
Put $X=\sum_{j=1}^mX_j$ and
$\sigma^2=\sum_{j=1}^m\operatorname{Var}X_j$.
Then, for every $z>0$,
\[
 \Prb(|X-\E X|\ge z)
 \le2\exp\left(-\frac{z^2}{2(\sigma^2+Lz/3)}\right).
\]
If $0\le X_j\le L$ for every $j\in[m]$, then $\sigma^2\le L\E X$.
\end{lemma}

We also use the following standard Chernoff bound; see
\cite[Theorems~2.8 and~2.10]{JansonLuczakRucinski2000}.

\begin{lemma}[Chernoff bound]\label[lemma]{lem:chernoff}
Let $X_1,\ldots,X_m$ be independent Bernoulli random variables.
Put $X=\sum_{j=1}^mX_j$ and $\mu=\E X$.
Then, for every $z>0$,
\[
 \Prb(|X-\mu|\ge z)
 \le2\exp\left(-\frac{z^2}{2(\mu+z/3)}\right).
\]
The same bound holds when $X_1,\ldots,X_m$ are independent
hypergeometric random variables.
\end{lemma}

\begin{lemma}[Hoeffding's inequality~\cite{Hoeffding1963}]\label[lemma]{lem:hoeffding}
Let $X_1,\ldots,X_m$ be independent random variables, and let
$a_j,b_j$ be real numbers such that $a_j\le X_j\le b_j$ almost surely
for every $j\in[m]$.
Put $X=\sum_{j=1}^mX_j$ and $V=\sum_{j=1}^m(b_j-a_j)^2$.
If $V>0$, then
$\Prb(|X-\E X|\ge z)\le2\exp(-2z^2/V)$ for every $z>0$.
When $V=0$, the variable $X$ is constant.
\end{lemma}

Let $Y_1,\ldots,Y_m$ be independent random variables, and let $X$ be
a random variable determined by them.
For $L>0$, we say that $X$ is $L$-\emph{Lipschitz} if changing the value of one $Y_j$,
with all other values fixed, changes $X$ by at most $L$.
For $c>0$, a nonnegative integer-valued $X$ is $c$-\emph{certifiable}
if the following holds.  For any integer $s\ge1$ and any outcome with
$X\ge s$, fixing the values of at most $cs$ of the variables
$Y_1,\ldots,Y_m$ in that outcome guarantees $X\ge s$,
regardless of the values of the other variables.
These fixed values form a \emph{certificate}.

\begin{lemma}[Talagrand's inequality; {\cite[Lemma~2.3]{CT2025}}]
\label[lemma]{lem:talagrand}
Let $Y_1,\ldots,Y_m$ be independent random variables, and let $X$ be
a nonnegative integer-valued random variable determined by them.
Suppose $X$ is $L$-Lipschitz and $c$-certifiable, where $L,c>0$.
If $\E X>0$ and $0\le z\le\E X$, then
\[
 \Prb\bigl(|X-\E X|>z+60L\sqrt{c\E X}\bigr)
 \le4\exp\left(-\frac{z^2}{8L^2c\E X}\right).
\]
If $\E X=0$, then $X=0$ almost surely.
\end{lemma}

\subsection*{The Local Lemma}
The number of parts is not bounded.
We therefore use the Local Lemma, rather than a union bound over all
parts, to make local estimates hold simultaneously.
A \emph{dependency graph} for a finite family $\cB$ of events is a graph on
$\cB$ in which each $B\in\cB$ is independent of any intersection of
other events not adjacent to $B$, each possibly complemented.

\begin{lemma}[Local Lemma~\cite{AlonSpencer2016}]\label[lemma]{lem:LLL}
Let $\cB$ be a finite family of events with a dependency graph.
Suppose numbers $x_B\in(0,1)$ satisfy
\[
 \Prb(B)\le x_B\prod_{B'\sim B}(1-x_{B'})
 \qquad\text{for every }B\in\cB.
\]
Then $\Prb(\bigcap_{B\in\cB}\overline B)\ge\prod_B(1-x_B)>0$.
In particular, positive probability follows if each event has probability
at most $p$, the dependency degree is at most $D$, and $ep(D+1)\le1$.
\end{lemma}

We also use the following standard consequence of the Lov\'asz Local
Lemma, stated in \cite[Theorem~2.1]{HaeuplerSahaSrinivasan2011}.

\begin{lemma}[Conditional Local Lemma]
\label[lemma]{lem:conditional-LLL}
Let $\mathcal X$ be a finite family of independent random variables,
and let $\cB$ be a finite family of events.
For each $B\in\cB$, fix a subfamily $\mathcal X_B\subseteq\mathcal X$
that determines $B$.
Join distinct $B,C\in\cB$ when $\mathcal X_B\cap\mathcal X_C\ne\varnothing$.
Let $x_B\in(0,1)$, $B\in\cB$, satisfy the hypothesis of
\cref{lem:LLL} for this graph, and put
$\mathcal E=\bigcap_{B\in\cB}\overline B$.
Let $A$ be an event determined by a subfamily
$\mathcal X_A\subseteq\mathcal X$, and put
\[
 \cB(A)=\{B\in\cB:\mathcal X_B\cap\mathcal X_A\ne\varnothing\}.
\]
Then
\begin{equation}
 \Prb(A\mid\mathcal E)
 \le \Prb(A)\prod_{B\in\cB(A)}(1-x_B)^{-1}.
 \label{eq:conditional-LLL}
\end{equation}
\end{lemma}

For a graph $G$ with fixed parts $V_1,\ldots,V_k$, define its
\emph{interaction graph} $\Gamma$ on $[k]$ by joining $i$ to $j$ whenever
there is an edge between $V_i$ and $V_j$.
If $|V_i|\le n$ for every $i\in[k]$ and $\Delta(G)\le n$, then
$\Delta(\Gamma)\le n\Delta(G)\le n^2$.
The power $\Gamma^q$ joins distinct vertices at distance at most $q$;
for fixed $q$, it has maximum degree $O(n^{2q})$.
At each step, fix the outcomes of all preceding steps.
Suppose the choices made in different parts at this step are independent
under this conditioning.  For every $i\in[k]$, let $B_i$ be an event
determined by these choices in parts within distance $q$ of $i$.
Then $\Gamma^{2q}$ is a dependency graph for the events $B_i$.

\section{Completion via the Switching Lemma}\label{sec:switching}

Suppose we have disjoint ITs that leave few vertices uncovered in each
part. We partition the uncovered vertices into transversals. At each
step we take one of these transversals and insert its vertices into the
ITs of the packing. Each vertex replaces an original vertex in the same
part. The removed vertices must form an independent set, and no two
adjacent vertices inserted at this step may go into the same IT.
An IT in an auxiliary graph specifies replacements satisfying both
conditions. The removed vertices then form a new IT.

A vertex $x\in V_i$ is \emph{compatible} with an IT $E$ if
$d_G(x,E\setminus V_i)=0$.
Then replacing the vertex of $E$ in $V_i$ by $x$ preserves independence.
In the application of the following lemma, we first set aside $R_i$ in
each part. The vertices of $V_i\setminus R_i$ left uncovered by the
packing form $S_i$.

\begin{lemma}[Switching Lemma]\label[lemma]{lem:switching}
Fix $0<\eps\le1/2$, an integer $C\ge1$, and $0<\beta\le\eps/8$.
There is $n_0=n_0(\eps,C,\beta)$ such that the following holds for every $n\ge n_0$.
Let $G$ have $k\ge2$ parts $V_i$ of size $n$,
$\Delta(G)\le(1-\eps)n$, and $\ell(G)\le C$.
Suppose $\{E_a:a\in\cA\}$ is a family of $m$ disjoint ITs.
Identify $\cA$ with a subset of $[n]$ and give each vertex of $E_a$
label $a$.
In each part, let the uncovered vertices be $R_i\disjunion S_i$, with
$|R_i|=r\ge1$ and $|S_i|=s$.
Put $t=r+s=n-m$, $Q=\lfloor\beta n\rfloor$,
$R=\bigcup_iR_i$, $S=\bigcup_iS_i$, and $W=R\cup S$.
Assume
\begin{equation}
 t\le\eps Q/100,\qquad s\le\eps^2r/50,\qquad \Delta(G[W])\le t.
 \label{eq:switch-input}
\end{equation}
Suppose $0<\xi<\zeta\le1$, with
$\xi\le\eps\zeta/100$ and $Q\le(\zeta-\xi)m$.
For each $i$, suppose there is a bipartite graph $\cC_i$ on $R_i$ and
$\cA$ such that $x$ is compatible with $E_a$ whenever $(x,a)\in E(\cC_i)$.
Suppose its degrees satisfy
\begin{equation}
 \begin{aligned}
 d_{\cC_i}(x)&\ge(\zeta-\xi)m
   &&\text{for every }x\in R_i,\\
 d_{\cC_i}(a)&\le(\zeta+\xi)r
   &&\text{for every }a\in\cA.
 \end{aligned}
 \label{eq:switch-compatibility}
\end{equation}
Then $G$ has a labelled IT-factor in which all but $t$ of the previously
covered vertices in each part retain their original labels.
\end{lemma}

For a given $x\in R_i$, the neighbors of $x$ in $\cC_i$ may form a
proper subset of the labels $a$ for which $x$ is compatible with $E_a$.

\begin{proof}
Write $W_i=R_i\cup S_i$. Throughout the proof, $E_a$ denotes the
original IT with label $a$, and $e_i(a)$ denotes its vertex in $V_i$.
The transversal obtained from $E_a$ keeps label $a$ after each replacement.

For $x\in W_i$, call $e_i(a)$ a candidate for $x$ if $x$ is compatible
with the original $E_a$. An ordering $x_{i,1},\ldots,x_{i,t}$ of each
$W_i$ partitions $W$ into the layers $X_h=\{x_{i,h}:i\in[k]\}$.
At step $h$, each $x_{i,h}$ will replace one of its candidates, and the
$k$ vertices replaced at that step will form a new IT.

\begin{claim}
We can choose a set $P(x)$ of $Q$ candidates for each $x\in W$ and order
each $W_i$ so that the following holds. For each $h\in[t]$, the set
$P_h=\bigcup_{i=1}^k P(x_{i,h})$ satisfies
\begin{equation}
 d_G(v,P_h)\le (1-\eps/3)Q
 \qquad\text{for every }v\in V(G).
 \label{eq:layer-bound}
\end{equation}
\end{claim}

\begin{proof}[Proof of the claim]
For $x\in R_i$, choose $P(x)$ uniformly among the $Q$-subsets of
\[
 \{e_i(a):(x,a)\in E(\cC_i)\}.
\]
Every vertex in this set is a candidate for $x$, and the set has size
at least $(\zeta-\xi)m\ge Q$. For $x\in S_i$, at most $d_G(x)$ of the
disjoint ITs $E_a$ contain a neighbor of $x$. Thus $x$ has at least
\[
 m-d_G(x)\ge \eps n-t\ge\eps n/2>Q
\]
candidates. Choose $P(x)$ uniformly among the $Q$-subsets of these
candidates. Choose a uniform random ordering of each $W_i$. All sets
and orderings are chosen independently.

Fix $i\in[k]$, $h\in[t]$, and $a\in\cA$. Since each vertex of $W_i$
occupies position $h$ with probability $1/t$,
\[
 \Prb(e_i(a)\in P_h)
 =\frac1t\sum_{x\in W_i}\Prb(e_i(a)\in P(x)).
\]
For $x\in R_i$, the summand is $Q/d_{\cC_i}(x)$ if
$(x,a)\in E(\cC_i)$, and zero otherwise. There are at most
$(\zeta+\xi)r$ nonzero summands from $R_i$, each at most
$Q/((\zeta-\xi)m)$. Each summand from $S_i$ is at most
$2Q/(\eps n)$. Hence
\begin{equation}
 \Prb(e_i(a)\in P_h)
 \le \frac Qt\left(
 \frac{(\zeta+\xi)r}{(\zeta-\xi)m}+\frac{2s}{\eps n}\right).
 \label{eq:switch-label}
\end{equation}
Since $t\le\eps Q/100$ and $Q\le\beta n\le\eps n/8$, we have
$t/n\le\eps^2/800$. Together with $\xi/\zeta\le\eps/100$, this gives
\[
 \frac{\zeta+\xi}{\zeta-\xi}\le1+\frac{\eps}{20},
 \qquad
 \frac nm\le1+\frac{\eps}{20}.
\]
Also $2s/(\eps t)\le\eps/25$, since $s\le\eps^2r/50$.
Using $r/t\le1$ in \eqref{eq:switch-label}, we obtain
\[
 \Prb(e_i(a)\in P_h)
 \le\frac Qn\left(\left(1+\frac{\eps}{20}\right)^2
       +\frac{\eps}{25}\right)
 \le\left(1+\frac{\eps}{4}\right)\frac Qn.
\]

Now fix $v\in V(G)$ and $h\in[t]$. Summing over the original vertices
$e_i(a)$ adjacent to $v$ gives
\[
 \E\,d_G(v,P_h)
 \le\left(1+\frac{\eps}{4}\right)\frac Qn d_G(v)
 \le(1-\eps/2)Q.
\]
The terms $d_G(v,P(x_{i,h}))$ are independent over $i$. Each is at most
$C$, and at most $d_G(v)\le n$ parts meet $N_G(v)$. Hoeffding's
inequality therefore gives
\[
 \Prb\bigl(d_G(v,P_h)>(1-\eps/3)Q\bigr)
 \le 2\exp\!\left(-\frac{\eps^2Q^2}{18nC^2}\right)
 =e^{-\Omega(n)},
\]
where the implicit constant depends only on $\eps,\beta,C$.

For $j\in[k]$, let $B_j$ be the event that \eqref{eq:layer-bound} fails
for some $v\in V_j$ and $h\in[t]$. A union bound over these $nt\le n^2$
pairs gives $\Prb(B_j)\le n^2e^{-\Omega(n)}$. Let $\Gamma$ be the
interaction graph of $G$. To determine $B_j$, it suffices to know the
ordering and the sets $P(x)$ in each part adjacent to $j$ in $\Gamma$.
The random choices in different parts are independent, so $\Gamma^2$ is
a dependency graph for the events $B_j$. Its maximum degree is at most
$n^4$. The Local Lemma gives an outcome avoiding all $B_j$, as required.
\end{proof}

Fix the sets and orderings given by the claim. We now perform the
replacements one layer at a time. Suppose we have made the replacements
in the first $h-1$ layers. Fix $x=x_{i,h}$. We may use $e_i(a)\in P(x)$ at
this step if it satisfies two conditions. First, $e_i(a)$ must still
belong to the transversal with label $a$. Second, $x$ must have no
neighbor among the vertices inserted into that transversal in earlier
layers.

Exactly $h-1$ original vertices in $V_i$ have been replaced in earlier
layers, so the first condition rules out at most $h-1$ vertices of
$P(x)$. If a neighbor of $x$ was inserted at an earlier step into the
transversal with label $a$, it can rule out only $e_i(a)$. All such
neighbors lie in $W$, so the second condition rules out at most
$d_{G[W]}(x)\le t$ vertices of $P(x)$. At least
$Q-2t$ vertices of $P(x)$ satisfy both conditions. Choose any
$q=Q-2t$ of them and denote this set by $A_h(x)$.

Form a graph $J_h$ with parts $A_h(x_{i,h})$, $i\in[k]$. For $i\ne j$,
join $e_i(a)\in A_h(x_{i,h})$ to $e_j(b)\in A_h(x_{j,h})$ if either
\[
 e_i(a)e_j(b)\in E(G),
 \qquad\text{or}\qquad
 a=b\ \text{ and }\ x_{i,h}x_{j,h}\in E(G).
\]
Fix $y=e_i(a)\in A_h(x_{i,h})$. Its neighbors under the first rule
lie in $N_G(y)\cap P_h$, so by \eqref{eq:layer-bound} there are at most
$(1-\eps/3)Q$ of them. Under the second rule, a part $A_h(x_{j,h})$
can contain a neighbor of $y$ only if $x_{j,h}$ is adjacent to
$x_{i,h}$. The only possible such neighbor in that part is $e_j(a)$.
Hence the second rule contributes at most $d_{G[W]}(x_{i,h})\le t$
neighbors in total. Within any one part $A_h(x_{j,h})\subseteq V_j$,
the first rule gives at most $C$ neighbors and the second gives at
most one. We conclude that
\[
 \Delta(J_h)\le(1-\eps/3)Q+t,
 \qquad
 \ell(J_h)\le C+1.
\]

Every part of $J_h$ has size $q$. Since $t\le\eps Q/100$,
\[
 q-\Delta(J_h)\ge\eps Q/3-3t\ge\eps q/6.
\]
Also $q=\Theta(n)$, so $C+1\le\lambda(\eps/6)q$ for sufficiently
large $n$. The Loh--Sudakov theorem with $\delta=\eps/6$ gives an IT
$Y_h$ of $J_h$.

For each $e_i(a)\in Y_h$, replace $e_i(a)$ by $x_{i,h}$ in the
transversal with label $a$. Make all replacements for this layer
simultaneously. The set of removed vertices is exactly $Y_h$.
It meets each $V_i$ once and is independent in $G$ by the first edge
rule in $J_h$.

To see that each labelled transversal is still independent, consider a
vertex $x_{i,h}$ just inserted into the transversal with label $a$. It
has no neighbor among the original vertices remaining in that
transversal because it is compatible with the original $E_a$. It has
no neighbor among the vertices inserted there in earlier layers by the
definition of $A_h(x_{i,h})$. Finally, if two adjacent vertices
$x_{i,h}$ and $x_{j,h}$ were both inserted into this transversal at the
current step, then $Y_h$ would contain both $e_i(a)$ and $e_j(a)$.
These two vertices are adjacent in $J_h$ by the second edge rule. Thus
each labelled transversal remains independent, and each still meets
every part exactly once because every replacement takes place within a
part.

After all $t$ steps, the $m$ labelled ITs together with
$Y_1,\ldots,Y_t$ partition $V(G)$.
Assign the $t$ unused labels in $[n]\setminus\cA$ bijectively to
$Y_1,\ldots,Y_t$. Each $Y_h$ contains one previously covered vertex
from each part, and only these vertices change their labels.
\end{proof}

\section{Factors with bounded local degree}\label{sec:bounded}

We now construct an IT-packing and compatibility graphs satisfying the
hypotheses of \cref{lem:switching}.
The main result of this section is the following bounded local degree
case of \cref{thm:main}. Throughout this section and \cref{app:nibble},
we omit floors and ceilings in set sizes and numbers of iterations.

\begin{theorem}\label[theorem]{thm:bounded-local}
For every $0<\eps\le1/2$ and every integer $C\ge1$, there is $n_0$
such that every multipartite graph $G$ with common part size $n\ge n_0$,
$\Delta(G)\le(1-\eps)n$, and $\ell(G)\le C$ has an IT-factor.
\end{theorem}

We first choose a reserved set $R_i$ in each part and put $R=\bigcup_iR_i$.
In each round we apply \cref{lem:round} to the graph induced by $R$
and the remaining uncovered vertices outside $R$. The new ITs lie
outside $R$. After the last round we apply \cref{lem:switching}.

\subsection{Proof of Theorem~\ref{thm:bounded-local}}\label{sec:outer-rounds}
Choosing the reserved sets requires only the maximum degree bound.

\begin{lemma}\label[lemma]{lem:reservoir}
Fix $0<\eps\le1/2$ and $0<\rho\le\eps/4$.
For sufficiently large $n$, let $G$ have parts $V_i$ of size $n$ and
$\Delta(G)\le(1-\eps)n$.
There are sets $R_i\subseteq V_i$ of size $r=\rho n$
such that $d_G(v,\bigcup_iR_i)\le(1-\eps/2)r$ for every $v\in V(G)$.
\end{lemma}

\begin{proof}
Choose each $R_i$ uniformly among the $r$-subsets of $V_i$, independently over $i$.
For fixed $v$, the random variables $d_G(v,R_i)$, $i\in[k]$, are
independent and hypergeometric.  Their sum $d_G(v,\bigcup_iR_i)$ has mean
$\mu=(r/n)d_G(v)\le(1-\eps)r$.
By \cref{lem:chernoff},
\[
 \Prb\bigl(d_G(v,\textstyle\bigcup_iR_i)>(1-\eps/2)r\bigr)
 \le2\exp\left(-\frac{\eps^2r}{8(1+\eps/6)}\right)
 =e^{-\Omega(n)}.
\]
For each $i\in[k]$, let $B_i$ be the event that
$d_G(v,\bigcup_jR_j)>(1-\eps/2)r$ for some $v\in V_i$.
A union bound gives $\Prb(B_i)\le ne^{-\Omega(n)}$.
The event $B_i$ is determined by the sets $R_j$ with $j$ adjacent to $i$
in the interaction graph $\Gamma$ of $G$.
Thus $\Gamma^2$, with degree at most $n^4$, is a dependency graph.
\Cref{lem:LLL} gives the required sets.
\end{proof}

In the next lemma, each reserved set $R_i$ has size $r$, each remaining
set $U_i$ has size $s$, and $D$ bounds degrees into $\bigcup_iU_i$.
The parameter $n$ remains fixed throughout the rounds.
We postpone the proof of \cref{lem:round} to \cref{sec:round-proof}.

\begin{lemma}[One-round Lemma]\label[lemma]{lem:round}
Fix an integer $C\ge1$ and constants $0<\theta\le10^{-4}$,
$0<\alpha\le1/2$, and $0<\xi<1$.
For all sufficiently large $n$, there is a number
$\zeta=\zeta(n,\theta,\xi)\in[e^{-24/\theta},1]$ for which the following
holds.
Let $F$ have $k$ parts $V_i=R_i\disjunion U_i$, with $|R_i|=r$ and
$|U_i|=s$, where $r,s\ge\alpha n$ and $r+s\le n$.
Suppose $\Delta(F)\le n$ and $\ell(F)\le C$.
Put $R=\bigcup_iR_i$ and $H=F[\bigcup_iU_i]$.
Let $D$ be a real number satisfying
\[
(1-\theta)s\le D\le(1-2\theta/3)s,
\]
and suppose
\[
 d_F(x,V(H))\le D\qquad\text{for every }x\in V(F).
\]
Let $p=(\log n)^{-3}$, $b=ps$, and let $\cA$ be any
set of $b$ labels.
There are disjoint ITs $E_a$ of $H$, $a\in\cA$, such that, for
$H'=H-\bigcup_aE_a$,
\begin{equation}
 \begin{aligned}
 |V_i(H')|&=s-b &&\text{for every }i\in[k],\\
 d_F(x,V(H'))&\le(1-p+\theta^3p)D &&\text{for every }x\in V(F).
 \end{aligned}
 \label{eq:round-output}
\end{equation}
For each $i$, there is a bipartite graph $\cC_i$ on $R_i$ and $\cA$
whose edges $(x,a)$ satisfy $d_F(x,E_a\setminus V_i)=0$ and whose degrees
satisfy
\begin{equation}
 \begin{aligned}
 d_{\cC_i}(x)&\ge(\zeta-\xi)b
   &&\text{for every }x\in R_i,\\
 d_{\cC_i}(a)&\le(\zeta+\xi)r
   &&\text{for every }a\in\cA.
 \end{aligned}
 \label{eq:round-compat}
\end{equation}
The same $\zeta$ works for all graphs and all $r,s,D$ in these ranges.
\end{lemma}

The values $d_F(x,V(H))$ may be much smaller than $D$. For $x\in R$,
the degree bound in the last round controls the number of neighbors
of $x$ among the uncovered vertices outside $R$. When we take the union
of the compatibility graphs over all rounds, the common value of $\zeta$
gives a lower bound of $(\zeta-\xi)m$ at each reserved vertex and an
upper bound of $(\zeta+\xi)r$ at each label, where $m$ is the total
number of ITs constructed.

\begin{proof}[Proof of \cref{thm:bounded-local}]
The case $k=1$ is immediate, so assume $k\ge2$. We reserve $r$ vertices
in each part and use \cref{lem:round} to build disjoint ITs outside
the reserved sets. To apply \cref{lem:switching}, we stop when at most
$\eps^2r/50$ vertices outside the reserved set remain uncovered in each part.

Choose $0<\theta\le\min\{10^{-4},\eps/2\}$ sufficiently small in terms
of $\eps$, and put
\[
 \gamma=e^{-24/\theta},\qquad \beta=\xi=\gamma^2,\qquad \rho=\gamma^3.
\]
We may assume $\gamma\le\eps/400$. Then $\beta\le\eps/8$ and
$\rho\le\eps/4$. Set $r=\rho n$. By \cref{lem:reservoir},
we can choose sets $R_i\subseteq V_i$ of size $r$ so that every vertex
of $G$ has at most $(1-\eps/2)r$ neighbors in $R=\bigcup_iR_i$.

Put $p=(\log n)^{-3}$. In round $u$, the number of uncovered vertices
per part outside $R$ is $s_u=(1-p)^u(n-r)$, and we construct
$b_u=ps_u=s_u-s_{u+1}$ ITs. Let $U$ be the first index with
$s_U\le\eps^2r/50$. Since $s_{U-1}>\eps^2r/50$ and $p\le1/2$,
we have $\eps^2r/100<s_U\le ne^{-pU}$. Hence
\begin{equation}
 pU\le\log\frac{100n}{\eps^2r}
 =\frac{72}{\theta}+\log\frac{100}{\eps^2}.
 \label{eq:outer-round-count}
\end{equation}

At the start of round $u$, we use the degree bound $\lambda_us_u$, where
\[
 \lambda_u=1-\theta+2u\theta^3p.
\]
For sufficiently small $\theta$, \eqref{eq:outer-round-count} gives
$2U\theta^3p\le\theta/3$. Thus
\[
 1-\theta\le\lambda_u\le1-2\theta/3
 \qquad\text{for }0\le u\le U,
\]
as required by \cref{lem:round}. The degree bound for round $u+1$
follows from the one for round $u$. Indeed, $\lambda_u\le1$ and
$p\le1/2$ give
\begin{equation}
 (1-p+\theta^3p)\lambda_us_u
 \le(\lambda_u+2\theta^3p)(1-p)s_u
 =\lambda_{u+1}s_{u+1}.
 \label{eq:outer-degree-step}
\end{equation}

Fix $\alpha=\eps^2\rho/100$ and choose $\zeta\ge\gamma$ as in
\cref{lem:round}. We use this $\zeta$ in every round.
Start with $H_0=G-R$. Since $\theta+\rho\le\eps$,
\[
 d_G(x,V(H_0))\le(1-\eps)n
 \le(1-\theta)(n-r)=\lambda_0s_0
 \qquad\text{for every }x\in V(G).
\]
Suppose $u<U$. Assume that $H_u$ has $s_u$ vertices in each part and that
\[
 d_G(x,V(H_u))\le\lambda_us_u
 \qquad\text{for every }x\in R\cup V(H_u).
\]
Let $F_u=G[R\cup V(H_u)]$. It has $r+s_u\le n$ vertices in each part
and inherits the maximum and local degree bounds from $G$.
Since $r=\rho n$ and $s_u>\eps^2r/50$, both sizes are at least $\alpha n$.
Choose a set $\cA_u$ of $b_u$ labels disjoint from the label sets
used in earlier rounds. Apply \cref{lem:round} to $F_u$ with these
labels and $D=\lambda_us_u$. The lemma gives disjoint ITs
$E_a$, $a\in\cA_u$, in $H_u$. Delete them to obtain $H_{u+1}$. Each part now
has $s_{u+1}$ vertices, and \eqref{eq:outer-degree-step} gives
$d_G(x,V(H_{u+1}))\le\lambda_{u+1}s_{u+1}$ for every
$x\in R\cup V(H_{u+1})$. This completes the induction.

Let $S=V(H_U)$ and $S_i=S\cap V_i$. Each $S_i$ has size $s=s_U$.
The ITs from all $U$ rounds are pairwise disjoint and leave exactly
$R_i\disjunion S_i$ uncovered in part $i$. Every $x\in R\cup S$ has
at most $\lambda_Us\le s$ neighbors in $S$ and at most $(1-\eps/2)r$
neighbors in $R$. Hence
\[
 \Delta(G[R\cup S])\le(1-\eps/2)r+s\le r+s.
\]

Let $\cA=\bigcup_{u<U}\cA_u$ and $m=|\cA|=n-r-s$. For each $i$,
take the union of the compatibility graphs from all rounds to obtain
a graph $\cC_i$ on $R_i$ and $\cA$. For an edge $(x,a)$ of $\cC_i$,
let $u$ be the round in which $E_a$ was chosen. As $F_u$ is induced
in $G$ and contains both $x$ and $E_a$, we have
$d_G(x,E_a\setminus V_i)=d_{F_u}(x,E_a\setminus V_i)=0$ by
\cref{lem:round}. Thus $x$ is compatible with $E_a$ in $G$.
Since the label sets $\cA_u$ are disjoint, each $x\in R_i$ has degree
\[
 d_{\cC_i}(x)\ge\sum_{u<U}(\zeta-\xi)b_u=(\zeta-\xi)m.
\]
Each label $a\in\cA$ occurs in just one round, so
$d_{\cC_i}(a)\le(\zeta+\xi)r$.

It remains to check the size conditions of \cref{lem:switching}.
Since $s\le\eps^2r/50$, we have $t=r+s\le2r$ and $m=n-t\ge n/2$.
With $Q=\beta n=\gamma^2n$ and $\zeta\ge\gamma$, this gives
\[
 \frac{t}{Q}\le2\gamma\le\frac{\eps}{100},\qquad
 \frac{\xi}{\zeta}\le\gamma\le\frac{\eps}{100},\qquad
 (\zeta-\xi)m\ge(\gamma-\gamma^2)\frac n2\ge Q.
\]
\Cref{lem:switching} now gives an IT-factor of $G$.
\end{proof}

\subsection{Proof of the One-round Lemma}\label{sec:round-proof}
In one round we construct disjoint partial ITs in $H$, one for each
label in $\cA$, and then use \cref{lem:completion} to complete them.
During the construction we keep a bipartite graph on $R_i$ and $\cA$
for each $i$. An edge $(x,a)$ in this graph guarantees that $x$ has no
neighbor in the partial IT for $a$. We delete $(x,a)$ if a vertex
added for $a$ during completion is adjacent to $x$. Since the sets
added for different labels are disjoint, the number of edges deleted
at $x$ is at most the number of its neighbors added during completion.

For each $a\in\cA$, let $T_a^t$ be its partial IT after $t$ iterations,
and let $I_a^t=\{i\in[k]:T_a^t\cap U_i=\varnothing\}$. For each
$i\in I_a^t$, we keep a candidate set $P_{a,i}^t\subseteq U_i$.
Initially $T_a^0=\varnothing$ and $P_{a,i}^0=U_i$ for all $a$ and $i$.
Write
\[
 P_a^t=\bigcup_{i\in I_a^t}P_{a,i}^t,\qquad
 T^t=\bigcup_{a\in\cA}T_a^t.
\]
No vertex of $P_a^t$ has a neighbor in $T_a^t$. The candidate sets in
a part may overlap for different labels, and $P_a^t$ may contain vertices
of $T_{a'}^t$ for $a'\ne a$.

\smallskip
\noindent\phantomsection\label{sec:iteration}\textit{One iteration.}
Fix the outcome of the first $t$ iterations. All probabilities in this
step are conditional on that outcome. For each $a\in\cA$ and $i\in I_a^t$,
choose $v_{a,i}$ uniformly from $P_{a,i}^t$ and take a Bernoulli
variable $A_{a,i}$ of mean $p$. All these choices are independent.
Call $(a,i)$ \emph{active} if $A_{a,i}=1$. For each active $(a,i)$,
accept $v_{a,i}$ for $a$ if it lies outside $T^t$, no other active
pair chose $v_{a,i}$, and no active pair with label $a$ chose a neighbor
of $v_{a,i}$. Make these decisions simultaneously and add the vertices
accepted for $a$ to $T_a^t$ to obtain $T_a^{t+1}$.

For $v\in V(F)$ and $a\in\cA$, let $\pi_{v,a,t}$ be the probability
that some active pair with label $a$ chooses a neighbor of $v$.
For each active pair $(a,i)$, delete from the candidate sets for $a$
all neighbors of $v_{a,i}$, whether or not $v_{a,i}$ was accepted. Put $p_0=pD/s$. Under the hypotheses of
\cref{lem:nibble-step}, we have $\pi_{v,a,t}\le p_0$ by
\eqref{eq:round-proposal} below.

For each $a\in\cA$ and $v\in P_a^t$, take an additional Bernoulli
variable of mean $(p_0-\pi_{v,a,t})/(1-\pi_{v,a,t})$. Take these
variables independently of one another and of the vertex choices and
activations. Delete $v$ from the candidate set for $a$ also if its
variable equals one. At this point each $v\in P_a^t$ has
been deleted from the candidate set for $a$ with probability $p_0$. If $a$ accepted a vertex in $U_i$, discard its
candidate set in $U_i$. For each $i\in I_a^{t+1}$, let $P_{a,i}^{t+1}$
consist of the vertices of $P_{a,i}^t$ that survived the two deletion
rules. Then no vertex of $P_a^{t+1}$ has a neighbor in $T_a^{t+1}$.

\begin{lemma}[One-iteration Lemma]\label[lemma]{lem:nibble-step}
Assume the hypotheses of \cref{lem:round}. Fix $K>0$ and put
$T_*=K/(\theta p)$, $\delta=\theta^5$ and
$q=1-(1+2\delta)p$. Write $d(x)=d_F(x,V(H))$ and set
\[
 s_t^\pm=(1-p_0\pm p^2)^t s,\qquad D_t=(1-p+\theta p/2)^tD.
\]
Fix $0\le t<T_*$ and an outcome of the first $t$ iterations satisfying
\begin{align}
 s_t^-\le |P_{a,i}^t|&\le s_t^+
       &&(a\in\cA,\ i\in I_a^t),\label{eq:C1}\\
 d_F(x,P_a^t)&\le D_t
       &&(x\in V(F),\ a\in\cA),\label{eq:C2}\\
 |N_F(x)\cap T^t|&\ge (1-3\delta)p^2
       \biggl(\sum_{j=0}^{t-1}q^j\biggr)d(x)
       &&\bigl(x\in V(F),\ d(x)\ge(\log n)^{15}\bigr),\label{eq:C3}\\
 \sum_{a\in\cA}d_F(x,P_a^t)&\ge b(1-p-p_0-\delta p)^t d(x)
       &&(x\in V(F)).\label{eq:C4}
\end{align}
For each $i\in[k]$, let $B_i$ be the event that at $t+1$
\eqref{eq:C1} fails for a candidate set in $U_i$ or one of
\eqref{eq:C2}--\eqref{eq:C4} fails for a vertex $x\in V_i$.
Conditional on the fixed outcome, $\Prb(B_i)\le e^{-c(\log n)^2}$
for all sufficiently large $n$, where $c>0$ depends only on
$C,\theta,\alpha,K$. The event $B_i$ is determined by the trials in
parts at distance at most two from $i$ in the interaction graph of $F$.
\end{lemma}

We prove \cref{lem:nibble-step} in \cref{app:nibble} using the argument
of Chakraborti and Tran~\cite[Sections~3--5]{CT2025}. The following
lemma completes the partial ITs at the end of the round.

\begin{lemma}\label[lemma]{lem:completion}
There is an absolute constant $\overline\delta>0$ with the following
property. Fix $0<\delta_0\le\overline\delta$, and let $N$ be sufficiently
large in terms of $\delta_0$. Let $F$ be a multipartite graph with
parts $V_1,\ldots,V_k$ and maximum degree at most $N$. Let $\cA$ be
a set of $A$ labels. For each $a\in\cA$, fix $I_a\subseteq[k]$. For each $i\in I_a$,
let $P_{a,i}\subseteq V_i$ have size $L$. Write
$P_a=\bigcup_{i\in I_a}P_{a,i}$. Suppose $D\ge0$ satisfies
$d_F(x,P_a)\le D$ for every $x\in V(F)$ and $a\in\cA$. Assume also that
\[
 A\ge\frac{N}{(\log N)^4}
 \qquad\text{and}\qquad
 \frac{D+A}{L}\le\delta_0.
\]
Then there are vertices $y_i(a)\in P_{a,i}$ for all $a\in\cA$ and
$i\in I_a$ with the following properties. The sets
\[
 Y_a=\{y_i(a):i\in I_a\},\qquad a\in\cA,
\]
are pairwise disjoint, and each $Y_a$ is independent in $F$.
Every $x\in V(F)$ has fewer
than $\delta_0^{1/4}A$ neighbors in $\bigcup_{a\in\cA}Y_a$.
\end{lemma}

\begin{proof}[Proof of \cref{lem:round}]
Take $\delta_0=\min\{\overline\delta,(\xi/2)^4\}$, where
$\overline\delta$ is the constant in \cref{lem:completion}.
Choose $K$ so that $e^{-K/12}\le\delta_0/4$ and
$e^{-K/\theta}\le\theta^3/2$. We carry out $T_*=K/(\theta p)$ iterations
and then apply \cref{lem:completion} to complete each partial IT.

While constructing the partial ITs, we keep a bipartite graph
$\cC_i(t)$ on $R_i$ and $\cA$ for each $i$. Initially these graphs
are complete. Fix all choices through iteration $t$ and suppose
\eqref{eq:C1}--\eqref{eq:C4} hold at $t$. All probabilities for
iteration $t+1$ are conditional on these choices.

We first bound $\pi_{v,a,t}$ for $v\in V(F)$ and $a\in\cA$. Since
$p_0\le(1-2\theta/3)p$ and $p^2\le\theta p/12$ for large $n$,
$1-p_0-p^2$ exceeds $1-p+\theta p/2$ by at least $\theta p/12$.
Since $1-p_0-p^2\le1$, we obtain
\begin{equation}
 \frac{D_t}{s_t^-}
 =\frac Ds\left(\frac{1-p+\theta p/2}{1-p_0-p^2}\right)^t
 \le\frac Ds(1-\theta p/12)^t .
 \label{eq:ratio-decay}
\end{equation}
A union bound over $i\in I_a^t$, together with \eqref{eq:C1}
and \eqref{eq:C2}, gives
\begin{equation}
 \pi_{v,a,t}\le
 p\sum_{i\in I_a^t}\frac{d_F(v,P_{a,i}^t)}{|P_{a,i}^t|}
 \le p\,\frac{D_t}{s_t^-}
 \le p_0(1-\theta p/12)^t .
 \label{eq:round-proposal}
\end{equation}
In particular, the additional deletion probability for each candidate
is well defined.

Delete an edge $(x,a)$ of $\cC_i(t)$ if an active pair with label $a$
selects a neighbor of $x$. The probability $\pi_{x,a,t}$ of this
event may depend on $x$, $a$, and $F$. To obtain a common $\zeta$,
we arrange that each edge of $\cC_i(t)$ is deleted with probability
\[
 h_t=p(1-\theta p/12)^t .
\]
By \eqref{eq:round-proposal}, $\pi_{x,a,t}\le h_t$.
For each edge $(x,a)$ of $\cC_i(t)$, take an extra Bernoulli variable
of mean $(h_t-\pi_{x,a,t})/(1-\pi_{x,a,t})$. Take these variables
independently of each other and of the trials for the partial ITs and
candidate sets in iteration $t+1$. Delete $(x,a)$ also if its variable
equals one. Thus the probability of deleting $(x,a)$ is
$\pi_{x,a,t}+(1-\pi_{x,a,t})(h_t-\pi_{x,a,t})/(1-\pi_{x,a,t})=h_t$.
Write $\cC_i(t+1)$ for the graph that remains. If $(x,a)$ belongs to
$\cC_i(t+1)$, no active pair with label $a$ has selected a neighbor
of $x$ in any of the first $t+1$ iterations. In particular, $x$ has
no neighbor in $T_a^{t+1}$.

We claim that we can avoid every $B_i$
and at the same time ensure
\begin{equation}
 \begin{aligned}
 d_{\cC_i(t+1)}(x)&\ge(1-h_t)d_{\cC_i(t)}(x)-p^2b
       &&(x\in R_i),\\
 d_{\cC_i(t+1)}(a)&\le(1-h_t)d_{\cC_i(t)}(a)+p^2r
       &&(a\in\cA)
 \end{aligned}
 \label{eq:compat-step}
\end{equation}
for every $i$.
For fixed $x$, the deletions of its incident edges are independent
because the selections, activations and extra deletion variables for
different labels are independent. The number of edges deleted at $x$
has mean $h_t d_{\cC_i(t)}(x)\le pb$. By Chernoff's inequality, the
probability that this number exceeds its mean by more than $p^2b$
is at most $e^{-\Omega(p^3b)}$. This bounds the probability that the
first inequality in \eqref{eq:compat-step} fails at $x$.

For a fixed label $a$, let $Z$ count the edges incident to $a$ that
are deleted from $\cC_i(t)$ in iteration $t+1$. Its mean is
$\mu=h_td_{\cC_i(t)}(a)$. The second inequality in
\eqref{eq:compat-step} is equivalent to $Z\ge\mu-p^2r$.
This holds for every outcome if $\mu\le p^2r$.
Otherwise regard each pair $(v_{a,j},A_{a,j})$ as one independent trial.
Changing its outcome can affect only edges $(x,a)$ for which $x$ is
adjacent to the old or the new value of $v_{a,j}$. Each of these two
vertices has at most $C$ neighbors in $R_i$, so $Z$ changes by at
most $2C$. Changing the value of one extra deletion variable changes
$Z$ by at most one. Thus $Z$ is $2C$-Lipschitz.

For each deleted edge $(x,a)$, one trial outcome suffices to certify
its deletion. If an active pair $(a,j)$ selected a neighbor of $x$,
fix the value of $(v_{a,j},A_{a,j})$ for one such pair. Otherwise fix
the extra deletion variable for $(x,a)$ at one. Doing this for $m$
deleted edges fixes at most $m$ trial outcomes and guarantees $Z\ge m$.
Thus $Z$ is $1$-certifiable.
Apply \cref{lem:talagrand} with $z=p^2r/2<\mu$. Since $\mu\le pr$
and $r\ge\alpha n$, we have $120C\sqrt{\mu}\le120C\sqrt{pr}=o(p^2r)$.
It follows that
$\Prb(Z<\mu-p^2r)\le e^{-\Omega(p^3r)}$.

For each $i$ let $A_i$ be the event that $B_i$ occurs or that
\eqref{eq:compat-step} fails in $\cC_i$. By \cref{lem:nibble-step} and a union bound over
the $r+b$ possible failures of \eqref{eq:compat-step} in part $i$,
$\Prb(A_i)\le e^{-\Omega((\log n)^2)}$, since $b=\Theta(pn)$ and
$r=\Theta(n)$. Write $\Gamma$ for the interaction graph of $F$.
Assign the extra deletion variable for each edge of $\cC_i$ to part $i$.
Deletions in $\cC_i$ depend only on these variables and on the
selections and activations in parts adjacent to $i$. Together with \cref{lem:nibble-step}, this shows
that $A_i$ is determined by trials within distance two of $i$.
Thus $\Gamma^4$ is a dependency graph. It has maximum degree $O(n^8)$
because $\Delta(\Gamma)\le n^2$. The symmetric Local Lemma gives an outcome of iteration $t+1$
avoiding every $A_i$. In this outcome, \eqref{eq:compat-step} holds
and all four estimates \eqref{eq:C1}--\eqref{eq:C4} hold at $t+1$.
Since the four estimates hold at $t=0$, we can choose all $T_*$
iterations in this way.

Put $\zeta_t=\prod_{0\le j<t}(1-h_j)$. By induction on $t$,
\eqref{eq:compat-step} gives
\[
 \frac{d_{\cC_i(t)}(x)}{b}\ge\zeta_t-tp^2,\qquad
 \frac{d_{\cC_i(t)}(a)}{r}\le\zeta_t+tp^2.
\]
Both normalized degrees equal one at $t=0$. The induction step uses
$\zeta_{t+1}=(1-h_t)\zeta_t$ and
$(1-h_t)tp^2+p^2\le(t+1)p^2$.

Set $\zeta=\zeta_{T_*}$.
The choice of $K$ depends only on $\theta$ and $\xi$, so $T_*$ and
the sequence $(h_t)$ are the same for all $r,s,D$ in \cref{lem:round}.
For large $n$, $h_t\le p\le1/2$, and hence
\[
 \log\zeta\ge-2\sum_{t\ge0}p(1-\theta p/12)^t=-24/\theta.
\]
Also $T_*p^2=Kp/\theta\le\xi/2$ for large $n$.

Write $T_a=T_a^{T_*}$ and $T=\bigcup_aT_a$. For $d(x)\ge(\log n)^{15}$,
summing the geometric series in \eqref{eq:C3} yields
\[
 |N_F(x)\cap T|\ge
 p\,\frac{1-3\delta}{1+2\delta}(1-q^{T_*})d(x)
 \ge (1-\theta^3)p\,d(x).
\]
Here $q^{T_*}\le e^{-K/\theta}\le\theta^3/2$ and
$5\delta/(1+2\delta)\le\theta^3/2$. Removing $T$ leaves at most
$(1-p+\theta^3p)D$ neighbors of $x$ in $H$. For
$d(x)<(\log n)^{15}$ the same bound holds because $D=\Theta(n)$.

It remains to complete the partial ITs. For $a\in\cA$ and
$i\in I_a^{T_*}$, delete $T$ from $P_{a,i}^{T_*}$. This removes at
most $b$ vertices from each set, since every $T_a$ meets each part at
most once. By \eqref{eq:C1}, we can trim the sets to a common size
$L=s_{T_*}^{-}-b$. We have
$s_{T_*}^-\ge s(1-2p)^{T_*}=\Theta(n)$ and $b=O(pn)$, so
$L/s_{T_*}^-=1-o(1)$. For each $a$, let $P_a$ be the union of its
trimmed sets. By \eqref{eq:C2} and \eqref{eq:ratio-decay},
\[
 \frac{d_F(x,P_a)+b}{L}
 \le \frac{D_{T_*}+b}{L}
 \le e^{-K/12}+o(1)\le\delta_0
 \qquad(x\in V(F)).
\]
Since $s\ge\alpha n$, we also have $b=ps\ge n/(\log n)^4$
for large $n$. Apply \cref{lem:completion} with $N=n$, $A=b$ and
degree bound $D_{T_*}$. It gives disjoint independent sets $Y_a$,
one vertex from each trimmed set for $a$, such that
$d_F(x,\bigcup_aY_a)<\delta_0^{1/4}b$ for every $x$.
Each $Y_a$ lies outside $T$ and has no edge to $T_a$. Thus the
$E_a=T_a\cup Y_a$ are disjoint ITs. Removing them leaves exactly
$s-b$ vertices in each part and can only lower the degrees left
after removing $T$. This proves \eqref{eq:round-output}.

Finally delete from $\cC_i(T_*)$ every edge $(x,a)$ for which $x$ has
a neighbor in $Y_a$. Since the $Y_a$ are disjoint, the number of
edges deleted at $x$ is at most $d_F(x,\bigcup_aY_a)<\delta_0^{1/4}b$.
Every remaining edge $(x,a)$ satisfies $N_F(x)\cap E_a=\varnothing$.
The degree at $x$ is at least $(\zeta-T_*p^2-\delta_0^{1/4})b
\ge(\zeta-\xi)b$, and the degree at $a$ is at most
$(\zeta+T_*p^2)r\le(\zeta+\xi)r$. This proves \eqref{eq:round-compat}.
\end{proof}

\begin{proof}[Proof of \cref{lem:completion}]
Let $\mathcal Z=\{(a,i):a\in\cA,\ i\in I_a\}$. For each $z=(a,i)\in\mathcal Z$,
choose $X_z$ uniformly from $P_{a,i}$, independently over $z$. Put
$s=\delta_0^{1/4}A$.

For each unordered pair of distinct indices $z=(a,i)$ and $z'=(a',i')$,
define the bad event
\[
 W_{zz'}=
 \begin{cases}
  \{X_zX_{z'}\in E(F)\}, & a=a',\\
  \{X_z=X_{z'}\},        & a\ne a'.
 \end{cases}
\]
Avoiding these events ensures that the vertices chosen for each label
form an independent set and that the sets chosen for different labels
are disjoint. To control the number of chosen neighbors of each
vertex, define a second family of bad events. For each $x\in V(F)$ and
each $S\subseteq\mathcal Z$ of size $s$, let
\[
 W_{x,S}=\{X_z\in N_F(x)\text{ for every }z\in S\}.
\]
If none of the events $W_{x,S}$ occurs, then for every $x$ there
are fewer than $s=\delta_0^{1/4}A$ indices $z$ with $X_z\in N_F(x)$.

For each bad event $B$, define
$J(B)\subseteq\mathcal Z$ by
\[
 J(W_{zz'})=\{z,z'\},\qquad J(W_{x,S})=S.
\]
Whether $B$ occurs is determined by the choices $X_j$ with $j\in J(B)$.
Join distinct events $B$ and $B'$ when $J(B)\cap J(B')\ne\varnothing$.
This gives a dependency graph because the choices $X_j$ are independent.
Give $B$ weight $w(B)=2^{|J(B)|}\Prb(B)$. Events of probability zero
have weight zero and can be omitted when applying \cref{lem:LLL}.
It suffices to prove
\begin{equation}
 \sum_{B:\,z\in J(B)}w(B)\le\frac12
 \qquad\text{for every }z\in\mathcal Z.
 \label{eq:completion-variable-weight}
\end{equation}
Indeed, \eqref{eq:completion-variable-weight} gives
\[
 \prod_{B:\,z\in J(B)}(1-w(B))
 \ge 1-\sum_{B:\,z\in J(B)}w(B)\ge\frac12.
\]
Fix an event $B$. For every $B'\sim B$, the factor $1-w(B')$
occurs in the double product below once for each $z\in J(B)\cap J(B')$.
This intersection is nonempty, and all factors lie in $[0,1]$. Hence
\[
 \prod_{B'\sim B}(1-w(B'))
 \ge \prod_{z\in J(B)}\ \prod_{B':\,z\in J(B')}(1-w(B'))
 \ge 2^{-|J(B)|}.
\]
Multiplying by $w(B)$ gives the Local Lemma inequality for $B$.

To prove \eqref{eq:completion-variable-weight}, fix $z=(a,i)$. We first
bound the contribution from the events $W_{zz'}$. Condition on $X_z=u$.
For the other choices with label $a$, we sum the probabilities of
selecting a neighbor of $u$. This gives
\[
 \sum_{j\in I_a\setminus\{i\}}\Prb\bigl(uX_{(a,j)}\in E(F)\bigr)
 =\frac1L\sum_{j\in I_a\setminus\{i\}}d_F(u,P_{a,j})
 \le\frac DL.
\]
Since $u\in V_i$, the only choice for a label $a'\ne a$ that can
equal $u$ is the one in part $i$. If $i\in I_{a'}$, the probability
that $X_{(a',i)}=u$ is at most $1/L$. Averaging over $u\in P_{a,i}$ gives
\begin{equation}
 \sum_{z'\ne z}w(W_{zz'})
 =4\sum_{z'\ne z}\Prb(W_{zz'})
 \le\frac{4(D+A-1)}{L}\le4\delta_0.
 \label{eq:completion-pair-weight}
\end{equation}

We next bound the contribution from the events $W_{x,S}$ with $z\in S$.
For $x\in V(F)$ and $j=(a',i')\in\mathcal Z$, write
\[
 p_x(j)=\Prb(X_j\in N_F(x))=\frac{d_F(x,P_{a',i'})}{L}.
\]
For fixed $x$, summing over all indices $j$ gives
\[
 \sum_{j\in\mathcal Z}p_x(j)
 =\frac1L\sum_{a'\in\cA}d_F(x,P_{a'})\le\frac{AD}{L}.
\]
For fixed $z$, summing over the vertices $x$ gives
\[
 \sum_{x\in V(F)}p_x(z)=\frac1L\sum_{u\in P_{a,i}}d_F(u)\le N.
\]

By independence, $\Prb(W_{x,S})=\prod_{j\in S}p_x(j)$. For $S$
containing $z$, factor out $p_x(z)$. The product over the remaining
$s-1$ indices occurs $(s-1)!$ times in the expansion of
$(\sum_{j\ne z}p_x(j))^{s-1}$. Hence
\begin{align*}
 \sum_{x\in V(F)}
 \sum_{\substack{S\subseteq\mathcal Z\\ |S|=s,\ z\in S}}w(W_{x,S})
 &\le \frac{2^s}{(s-1)!}\sum_{x\in V(F)}
 p_x(z)\left(\sum_{j\ne z}p_x(j)\right)^{s-1}\\
 &\le \frac{2^sN}{(s-1)!}\left(\frac{AD}{L}\right)^{s-1}\\
 &\le 2N\left(\frac{2eAD}{L(s-1)}\right)^{s-1}.
\end{align*}
Since $s-1\ge s/2$ for large $N$ and $D/L\le\delta_0$, the last expression is at most
\[
 2N\bigl(4e\delta_0^{3/4}\bigr)^{s-1}.
\]
Choose $\overline\delta>0$ so that $4e\overline\delta^{3/4}\le1/2$
and $4\overline\delta\le1/4$. For fixed $\delta_0>0$, the lower bound
$A\ge N/(\log N)^4$ implies $s/\log N\to\infty$. Thus the contribution
from the events $W_{x,S}$ is at most $1/4$ for sufficiently large $N$.
Together with \eqref{eq:completion-pair-weight}, this proves
\eqref{eq:completion-variable-weight}.

\Cref{lem:LLL} now gives a choice avoiding all bad events.
Taking $y_i(a)=X_{(a,i)}$ gives the desired sets.
\end{proof}

\section{Partition Lemma and proof of \texorpdfstring{\cref{thm:main,thm:spread}}{Theorems \ref{thm:main} and \ref{thm:spread}}}\label{sec:partitions}

We now deduce \cref{thm:main,thm:spread} from the following partition lemma.
It gives a random partition with the size and degree bounds needed
to apply \cref{thm:bounded-local} and the probability bound used to
prove \cref{thm:spread}.
Building on the work of Loh and Sudakov~\cite[Section~3]{LohSudakov2007},
Chakraborti and Tran~\cite[Section~6]{CT2025} obtained a lemma with
similar degree bounds.
We adapt their arguments to obtain our probability bound, deferring
the proof to \cref{app:partition}.

\begin{lemma}\label[lemma]{thm:partition}
Fix $0<\eps\le1/2$ and an integer $N_*\ge1$.
There are $\gamma,A>0$ and integers $n_0,B$, depending only on
$\eps,N_*$, with the following property.
For each $n\ge n_0$, there are a finite index set $\Lambda$ and integers
$n_\lambda\in[N_*,B]$ with $\sum_\lambda n_\lambda=n$.
These depend only on $\eps,N_*,n$.
Let $G$ have $k\ge2$ parts $V_i$ of size $n$,
$\Delta(G)\le(1-\eps)n$, and $\ell(G)\le\gamma n$.
There is a distribution on ordered partitions
$V_i=\mathop{\disjunion}_{\lambda\in\Lambda}V_i^\lambda$ such that every
outcome satisfies
\[
 |V_i^\lambda|=n_\lambda
 \qquad\text{for every }i\in[k]\text{ and }\lambda\in\Lambda.
\]
Writing $G_\lambda=G[\bigcup_iV_i^\lambda]$, every outcome also satisfies
\[
 \Delta(G_\lambda)\le(1-\eps/4)n_\lambda,
 \qquad \ell(G_\lambda)\le11
 \qquad\text{for every }\lambda\in\Lambda.
\]
Moreover,
\begin{equation}
 \Prb\bigl(v_j\in V_{i_j}^{\lambda_j}\text{ for all }j\in[t]\bigr)
 \le(A/n)^t
 \label{eq:partition-spread}
\end{equation}
for every $t\ge1$, all distinct vertices $v_1,\ldots,v_t\in V(G)$ with
$v_j\in V_{i_j}$, and all $\lambda_1,\ldots,\lambda_t\in\Lambda$.
\end{lemma}

\begin{proof}[Proof of \cref{thm:main,thm:spread}]
Fix $0<\eps<1$.  Let $G$ be a graph with $k\ge1$ parts
$V_1,\ldots,V_k$ of size $n\ge n_0$,
$\Delta(G)\le(1-\eps)n$, and $\ell(G)\le\gamma n$,
where $\gamma,n_0$ will be chosen below.
For $k=1$, singleton sets give the factor required by \cref{thm:main}.
We may assume $k\ge2$ and $0<\eps\le1/2$.
For larger $\eps$, use the constants obtained with $\eps=1/2$.

Choose $N_*$ from \cref{thm:bounded-local}, with local degree bound $11$
and degree parameter $\eps/4$.
Apply \cref{thm:partition} with $\eps,N_*$, and take its
$\gamma,n_0$ in the two main statements.
Every final graph $G_\lambda$ has part size at least $N_*$,
maximum degree at most $(1-\eps/4)n_\lambda$, and local degree at most
$11$.  It therefore has an IT-factor by \cref{thm:bounded-local}.

The sizes $n_\lambda$ are fixed in advance.
Partition $[n]$ into sets $J_\lambda$ with $|J_\lambda|=n_\lambda$.
For each $\lambda$ and each induced graph $G_\lambda$ that can arise
from the partition in \cref{thm:partition}, fix an IT-factor.
Label its members bijectively by $J_\lambda$.
Sample the partition and use these fixed factors.
Their vertex sets are disjoint and cover $V(G)$.
Each IT meets every original part once, so their union is a labelled
IT-factor $c$.  This proves \cref{thm:main}.

For distinct vertices $v_j\in V_{i_j}$ and labels $a_j\in[n]$, $j\in[t]$, let
$\lambda_j$ be the unique index with $a_j\in J_{\lambda_j}$.
The event $c(v_j)=a_j$ requires $v_j\in V_{i_j}^{\lambda_j}$.
Therefore
\[
 \Prb\bigl(c(v_j)=a_j\text{ for all }j\in[t]\bigr)
 \le\Prb\bigl(v_j\in V_{i_j}^{\lambda_j}\text{ for all }j\in[t]\bigr)
 \le(A/n)^t.
\]
Taking $A_\eps=A$ proves \cref{thm:spread}.
\end{proof}

\section{Applications}\label{sec:applications}

\subsection{Factor thresholds and clique factors}\label{sec:thresholds}
We begin with $[k,n,d]$-graphs.
The degree bound $d(k-1)$ gives the upper bound on $f_d(k)$.
The following constructions show why the leading term is $kd$, and why
one more vertex is needed when $kd$ is odd.

\begin{proposition}\label[proposition]{prop:fixed-lower}
For all integers $k\ge2$ and $d\ge1$, we have $f_d(k)\ge kd$.
If $kd$ is odd, then $f_d(k)\ge kd+1$.
\end{proposition}

\begin{proof}
Take $k$ parts of size $kd-1$ and mark $d$ vertices in each part.
Join all marked vertices in different parts, leaving the other vertices
isolated.  The local degree is $d$.
An IT contains at most one marked vertex, so covering the $kd$ marked
vertices requires at least $kd$ ITs.
A factor would have only $kd-1$ members.

Now let $k$ and $d$ be odd.
We use the partite complement of
\cite[Construction~1.2]{KeevashMycroft2015}.
Take parts $V_i$ of size $kd$ and split each into $k$ sets $V_i^j$ of
size $d$.
For all distinct $i,i'$, join $V_i^j$ completely to $V_{i'}^j$ for
$j\ge3$, and join $V_i^1$ completely to $V_{i'}^2$.
There are no other edges.
Every vertex has exactly $d$ neighbors in each other part.
Write $W_j=\bigcup_iV_i^j$.

Suppose there were a factor of $kd$ ITs.
Each IT meets $W_j$ in at most one vertex for $j\ge3$.
Since $|W_j|=kd$, each IT must meet each such $W_j$ exactly once.
Its two remaining vertices lie in $W_1\cup W_2$.
They cannot lie in different sets $W_1,W_2$, since they belong to
different original parts and are adjacent.
Thus every IT contains either zero or two vertices of $W_1$.
This cannot cover the odd number $|W_1|=kd$.
\end{proof}

\begin{proof}[Proof of \cref{cor:fixed-local}]
Fix $\eta>0$ and apply \cref{thm:main} with
$\eps=\eta/(2+\eta)$.
Let $\gamma,n_0$ be its constants.
Choose $k_0$ so large that
$((1+\eta/2)(k_0-1))^{-1}\le\gamma$,
$(1+\eta/2)(k_0-1)\ge n_0$, and $\eta(k_0-1)/2\ge1$.
Let $G$ be a $[k,n,d]$-graph, where $k\ge k_0$, $d\ge1$, and
$n\ge(1+\eta/2)d(k-1)$.  Then
\[
 \Delta(G)\le d(k-1)\le(1-\eps)n,
 \qquad \frac{\ell(G)}n\le\frac dn
 \le\frac1{(1+\eta/2)(k-1)}\le\gamma.
\]
Also $n\ge n_0$, so $G$ has a factor.
To include the rounding error, put $m=\lceil(1+\eta/2)d(k-1)\rceil$.
The preceding argument applies to every integer $n\ge m$, and
\[
 f_d(k)\le m\le(1+\eta/2)d(k-1)+1\le(1+\eta)d(k-1).
\]
The last step uses $\eta d(k-1)/2\ge1$.
Together with \cref{prop:fixed-lower}, this gives
$1\le f_d(k)/(kd)\le(1+\eta)(1-1/k)$.
Since $k_0$ is independent of $d$, the asymptotic statement is uniform
in $d$.
\end{proof}

\begin{proof}[Proof of \cref{cor:multipartite-HS}]
Fix $0<\eps<1$.
Choose $\gamma,n_1$ from \cref{thm:main} for $\eps$, and take an integer
$k_0\ge\max\{2,\gamma^{-1}\}$.
Choose $n_0\ge n_1$ such that $n_0\ge N(k,\eps/k)$ for every
$2\le k\le k_0$, where $N$ is supplied by \cref{thm:fixed-k-HS}.
Let $G$ satisfy the assumptions of the corollary.
If $2\le k\le k_0$, then \cref{thm:fixed-k-HS} with $c=\eps/k$
gives a $K_k$-factor.
For $k>k_0$, form the partite complement $H$ of $G$.
We have $d_H(v,V_j)=n-d_G(v,V_j)\le(1-\eps)n/k$ for every $j\in[k]$
and every $v\in V(G)\setminus V_j$.
Consequently,
\[
 \ell(H)\le(1-\eps)n/k\le\gamma n,
 \qquad \Delta(H)\le(k-1)(1-\eps)n/k\le(1-\eps)n.
\]
An IT-factor of $H$, supplied by \cref{thm:main}, is a $K_k$-factor of $G$.
\end{proof}

\subsection{Coloring applications}\label{sec:colouring-packing}
For a list assignment $L$ with $|L(v)|=n$ for every $v\in V(G)$,
its \emph{list cover} has
parts $V_v=\{(v,c):c\in L(v)\}$.
Two vertices $(u,c)$ and $(v,c')$ are adjacent exactly when
$uv\in E(G)$ and $c=c'$.
Its ITs are proper list colorings.
An IT-factor is therefore a collection of $n$ such colorings using
each color in each list exactly once.

\begin{proof}[Proof of \cref{cor:colouring-packing}]
Fix $\eta>0$, put $\eps=\eta/(1+\eta)$, and choose $\gamma,n_0$ from
\cref{thm:main}.
Take $D_0$ with $(1+\eta)D_0\ge\max\{n_0,\gamma^{-1}\}$.
Let $H$ be an $n$-fold correspondence cover with
$\Delta(H)\le D$, where $D\ge D_0$ and $n\ge(1+\eta)D$.
Then $\Delta(H)\le(1-\eps)n$, $\ell(H)\le1\le\gamma n$, and
$n\ge n_0$.  The main theorem gives a factor.

For a correspondence cover of $G$, a vertex in the part indexed by
$v\in V(G)$ has at most one neighbor in each part indexed by a vertex
of $N_G(v)$.  Thus every such cover has maximum degree at most $\Delta(G)$.
Taking $n=\lceil(1+\eta)\Delta(G)\rceil$ therefore gives
$\chi_c^*(G)\le(1+\eta)\Delta(G)+1$ for large $\Delta(G)$.
Every list cover is a correspondence cover, so
$\chi_\ell^*(G)\le\chi_c^*(G)$.
Letting $\eta\to0$ proves the asymptotic conclusion.
\end{proof}

The same argument used by Loh and Sudakov for a clique-free
transversal~\cite[Theorem~1.2]{LohSudakov2007} gives a factor version.
For each integer $s\ge2$, the next corollary strengthens $K_s$-freeness
to $(s-1)$-colorability.

\begin{corollary}\label[corollary]{cor:colourable}
For every $0<\eps<1$, there are $\gamma>0$ and $n_0$ such that the
following holds for every integer $s\ge2$.
If $G$ has common part size $n\ge n_0$,
$\Delta(G)\le(s-1)(1-\eps)n$, and $\ell(G)\le\gamma n$, then it has a
partition into $n$ transversals, each inducing an $(s-1)$-colorable graph.
In particular, all these transversals are $K_s$-free.
The coefficient $s-1$ is asymptotically sharp even for local degree $1$.
\end{corollary}

\begin{proof}
Take $\gamma,n_0$ from \cref{thm:main} for the given $\eps$.
Choose a coloring $\phi:V(G)\to[s-1]$ minimizing the number of
monochromatic edges.
Let $d_j(v)$ be the number of neighbors of $v$ colored $j$.
Recoloring $v$ cannot decrease the number of monochromatic edges, so
$d_{\phi(v)}(v)\le d_j(v)$ for every $v\in V(G)$ and every $j\in[s-1]$.
Summing gives $(s-1)d_{\phi(v)}(v)\le d_G(v)$ for every $v\in V(G)$.
The spanning subgraph $G_0$ of monochromatic edges therefore satisfies
$\Delta(G_0)\le(1-\eps)n$ and $\ell(G_0)\le\ell(G)$.
By our choice of $\gamma,n_0$, \cref{thm:main} gives an IT-factor of $G_0$.
On each of its ITs, the coloring $\phi$ is proper for all edges of $G$:
an edge with equal colors would belong to $G_0$.

For sharpness, take $n$ disjoint copies of $K_{(s-1)n+1}$ and form
$(s-1)n+1$ parts, each taking one vertex from every clique.
The part size is $n$, maximum degree is $(s-1)n$, and local degree is $1$.
Every transversal has at least $s$ vertices in one clique.
Thus no $K_s$-free transversal exists at this boundary.
\end{proof}

\subsection{Counting factors}\label{sec:counting}
\begin{corollary}\label[corollary]{cor:counting}
For every $0<\eps<1$, there are $\gamma,C_\eps>0$ and $n_0$ such that
all graphs $G$ with $k\ge2$ parts of size $n\ge n_0$,
$\Delta(G)\le(1-\eps)n$, and $\ell(G)\le\gamma n$ satisfy
\[
 (n!)^{k-1}e^{-C_\eps kn}\le F(G)\le(n!)^{k-1}.
\]
Here $F(G)$ counts IT-factors without ordering their members.
\end{corollary}

\begin{proof}
Take $\gamma,n_0,A_\eps$ and the distribution from \cref{thm:spread}.
By \eqref{eq:factor-spread} with $t=kn$, each labelled factor has
probability at most $(A_\eps/n)^{kn}$.
Since these probabilities sum to one, there are at least
$(n/A_\eps)^{kn}$ labelled factors.
Every unlabelled factor has $n!$ labellings, so
\[
 F(G)\ge\frac{(n/A_\eps)^{kn}}{n!}
 \ge(n!)^{k-1}A_\eps^{-kn}
 =(n!)^{k-1}e^{-C_\eps kn},
\]
where $C_\eps=\log A_\eps>0$ and we used $n!\le n^n$.
For the upper bound, discard all edges and fix the first part.
A factor is determined by a bijection from this part to each of the
other $k-1$ parts, giving $(n!)^{k-1}$ possibilities.
\end{proof}

\subsection{Rainbow decompositions}\label{sec:rainbow}
A \emph{full rainbow matching} contains exactly one edge of each color.
For a proper edge-coloring, its color classes form independent parts
in the line graph, and full rainbow matchings correspond to ITs.

A theorem of Delcourt and Postle~\cite[Theorem~2.11]{DelcourtPostle2026}
implies that, for every fixed $\eta>0$, a properly edge-colored graph
with $n$ edges of each color and $n\ge(1+\eta)\Delta(G)$ contains
$(1-o(1))n$ edge-disjoint full rainbow matchings as $n\to\infty$.
The following corollary gives a complete decomposition and a counting
bound under a stronger condition on the size of each color class.

\begin{corollary}\label[corollary]{cor:rainbow}
For every $0<\eps<1$, there are $n_0,C_\eps$ such that the following
holds.
Let $G$ be a properly edge-colored graph of maximum degree at most $D$,
with $k\ge2$ colors and exactly $n\ge n_0$ edges of each color.
If $2D-2\le(1-\eps)n$, then $E(G)$ can be partitioned into $n$ full
rainbow matchings.
There are at least $(n!)^{k-1}e^{-C_\eps kn}$ such partitions, counted
without ordering the matchings.
\end{corollary}

\begin{proof}
Let $H$ be the line graph, partitioned into the color classes of $G$.
For an edge $uv$, the corresponding vertex has degree
$d_G(u)+d_G(v)-2\le2D-2$.
An edge meets at most two edges of any fixed different color, since
the coloring is proper.  Hence $\ell(H)\le2$.
Choose $\gamma$ no larger than the constants in \cref{thm:main,cor:counting},
and take $n_0$ at least their thresholds and $2/\gamma$.
Both results apply to $H$.
IT-factors of $H$ correspond bijectively to partitions of $E(G)$
into full rainbow matchings.
\end{proof}

The same existence argument applies to hypergraphs of bounded rank,
without a codegree assumption.
Fix $h\ge2$ and $0<\eps<1$, and take $\gamma,n_0$ from
\cref{thm:main} for this $\eps$.
Let $H$ be a hypergraph with maximum edge size at most $h$ and maximum
vertex degree at most $D$.
Suppose intersecting hyperedges have different colors and every color
class has $n$ edges.
Form the graph whose vertices are the hyperedges, with adjacency given
by nonempty intersection.  Its maximum degree is at most $h(D-1)$.
Each hyperedge meets at most $h$ edges of another color, so the local
degree relative to the color classes is at most $h$.
Thus, if $n\ge\max\{n_0,h/\gamma\}$ and $h(D-1)\le(1-\eps)n$,
\cref{thm:main} gives a decomposition into full rainbow matchings.

\section{Concluding remarks}\label{sec:concluding}

\subsection*{Exact factor thresholds}
The leading term $f_d(k)=(1+o(1))kd$ is uniform in $d$, but the additive
error remains undetermined.
The modified Fischer conjecture predicts
\[
 f_d(k)=
 \begin{cases}
 kd,& kd\text{ even},\\
 kd+1,& kd\text{ odd},
 \end{cases}
 \qquad(k\ge2,\ d\ge1).
\]
Both lower bounds were proved in \cref{prop:fixed-lower}.
For $d=1$, the formula is Yuster's conjecture~\cite[Conjecture~1]{Yuster2021}.
In this case, Zhang~\cite[Theorem~1]{ZhangYuster2026} proved that
$f_1(k)\le k+O(k^{20/21})$.

To obtain the predicted upper bounds from the modified Fischer
conjecture, let $G$ be a $[k,n,d]$-graph with $n\ge kd$.
Its partite complement has minimum partite degree at least
$n-d\ge(1-1/k)n$.
The conjecture gives a $K_k$-factor unless $n$ is odd, $k\mid n$, and
the complement is $\Gamma_{n,k,k}$.
Here $\Gamma_{n,k,k}$ is the partite complement of the second graph
constructed in the proof of \cref{prop:fixed-lower}, with each set
$V_i^j$ of size $n/k$.
In this case, $\ell(G)=n/k\le d$, so $n=kd$ with $kd$ odd.
The exact theorem of Keevash and
Mycroft~\cite[Theorem~1.1]{KeevashMycroft2015} already gives these values
for each fixed $k$ and sufficiently large $d$.
It remains to prove the bounds for all $k,d$.

\subsection*{From one independent transversal to a factor}
For a $[k,n,1]$-graph, a simple greedy argument guarantees an IT whenever
$n\ge k$. On the other hand, \cref{prop:fixed-lower} shows that $n=k$
does not suffice for an IT-factor when $k$ is odd. More generally, how
much larger must the parts be to guarantee an IT-factor than to guarantee
a single IT?

For an integer $\Delta\ge1$, let $M(\Delta)$ be the least nonnegative
integer $m$ such that every multipartite graph of maximum degree at
most $\Delta$ and local degree at most $1$ has an IT when all parts have
size at least $\Delta+m$.
Loh and Sudakov~\cite[Section~6]{LohSudakov2007} asked whether $M(\Delta)$
is bounded by an absolute constant.
Define $M_{\mathrm{fac}}(\Delta)$ in the same way for an IT-factor,
requiring a common part size $n\ge\Delta+m$.
We have
\[
 2\le M(\Delta)\le M_{\mathrm{fac}}(\Delta)=o(\Delta)
 \qquad(\Delta\ge2).
\]
For the first inequality, the construction of Bohman and
Holzman~\cite[Section~2]{BohmanHolzman2002} gives a list cover of maximum
degree $\Delta$ with parts of size $\Delta+1$ and no IT
(see also~\cite[Theorem~5]{HaxellWdowinski2024}).
For the second, restrict each part to $\Delta+M_{\mathrm{fac}}(\Delta)$
vertices and take one IT from a factor of the resulting graph.
Finally, for any fixed $\eta>0$, apply \cref{thm:main} with
$\eps=\eta/(1+\eta)$ and $n\ge(1+\eta)\Delta$.
For large $\Delta$ we have $\Delta\le(1-\eps)n$ and $1\le\gamma n$,
so $M_{\mathrm{fac}}(\Delta)\le\eta\Delta+1$.

These estimates leave open how far apart the two thresholds can be.

\begin{question}\label[question]{question:factor-error}
Is there an absolute constant $C$ such that
$M_{\mathrm{fac}}(\Delta)\le M(\Delta)+C$ for every $\Delta\ge1$?
\end{question}

\smallskip
\subsection*{Acknowledgment}
The authors thank Tom Kelly for introducing the results of
Yuster~\cite{Yuster2021} and Cambie et al.~\cite{CambieEtAl2024} to them.

\smallskip
\subsection*{Note added}
The first revised version of this manuscript was available in early
September 2026. In December 2026, Zhang~\cite{Zhang2026} posted an
independent proof of the Loh--Sudakov conjecture on arXiv. In fact,
Zhang proved a stronger result by replacing the maximum degree condition
in \cref{thm:main} with the Ore-type condition
$d_G(u)+d_G(v)\le 2(1-\eps)n$ for every $uv\in E(G)$.

Zhang's proof first constructs $n$ disjoint partial ITs
and then completes them to an IT-factor via suitable perfect matchings
in auxiliary bipartite graphs. Our proof first constructs nearly $n$
disjoint ITs and then uses switchings to incorporate the uncovered vertices.

Combining Zhang's result~\cite[Theorem~2.1]{Zhang2026} with a slight
modification of \cref{thm:partition}, we obtain the spread bound in
\cref{thm:spread} under the same Ore-type condition.

\appendix
\section{The nibble estimates}\label[appendix]{app:nibble}

We prove \cref{lem:nibble-step} using the notation of the
\hyperref[sec:iteration]{parallel iteration} in \cref{sec:round-proof}.
The four estimates correspond to C1--C4 of Chakraborti and
Tran~\cite[Section~3]{CT2025}.
We follow the structure of their analysis in~\cite[Section~5]{CT2025},
giving the proofs for our parameters and acceptance rule below.

Fix $0\le t<T_*$ and the choices in the first $t$ iterations, assuming
the hypotheses of \cref{lem:nibble-step}.  Let $\Prb_t,\E_t$ denote
probability and expectation over iteration $t+1$ conditional on these
fixed choices.  Put $L_0=(\log n)^2$.
Implicit constants depend only on $C,\theta,\alpha,K$.
For every $a\in\cA$, let $J_a^0$ consist of those $i\in I_a^t$
for which $(a,i)$ is active, no other active pair selects $v_{a,i}$,
and no active pair with label $a$ selects a neighbor of $v_{a,i}$.
Put $J_a=\{i\in J_a^0:v_{a,i}\notin T^t\}$.
The vertex $v_{a,i}$ is accepted for $a$ exactly when $i\in J_a$.

\subsection{Sizes and selection bounds}
The following estimates correspond to Chakraborti and
Tran~\cite[Claims~5.1--5.3, pp.~200--201]{CT2025}.
Our initial parameters $s,D$ and number of iterations need not agree
with those in their construction, so we prove the estimates for our process.
For fixed $a\in\cA$ and $i\in I_a^t$, put $m=|P_{a,i}^t|$ and let
$Z$ count vertices deleted from $P_{a,i}^t$ before whole parts are discarded.
To apply concentration to $Z$, note that \eqref{eq:C1} gives
\[
 s(1-2p)^{T_*}\le s_t^{-}\le m\le s_t^{+}\le s\le n.
\]
Since $s\ge\alpha n$ and
$(1-2p)^{T_*}=\exp(-2K/\theta+O(p))$, we have $m=\Theta(n)$.
Also $(1-\theta)p\le p_0\le p$, so
$\mu:=\E_tZ=p_0m=\Theta(pn)$.
Regard each $(v_{a,j},A_{a,j})$ as one trial. Changing its outcome
affects at most $2C$ vertices of $P_{a,i}^t$, and changing the value
of one extra deletion variable affects at most one vertex.
For each deleted vertex $u$, one trial suffices to certify its deletion.
If an active pair with label $a$ selected a neighbor of $u$, fix the
outcome of that pair. Otherwise fix the extra deletion variable for
$(u,a)$ at one. Thus $Z$ is $2C$-Lipschitz and $1$-certifiable.
In \cref{lem:talagrand}, take $z=(\log n)\sqrt\mu/2$.
For large $n$, $120C\sqrt\mu\le z\le\mu$, giving
\[
 \Prb_t(|Z-\mu|>(\log n)\sqrt\mu)
 \le4e^{-(\log n)^2/(128C^2)}.
\]
Since $(\log n)\sqrt\mu=o(p^2s_t^{-})$, this proves \eqref{eq:C1}
at $t+1$ for this pair whenever its part remains.
Let $Q_{w,a}$ count pairs with label $a$ that select a neighbor of $w$,
and let $M_w$ count all pairs that select $w$.
Each is a sum of independent Bernoulli random variables, with
\[
 \E_tQ_{w,a}=\sum_{i\in I_a^t}\frac{d_F(w,P_{a,i}^t)}{|P_{a,i}^t|}
 \le\frac{D_t}{s_t^{-}}\le1,\qquad
 \E_tM_w\le\frac b{s_t^{-}}\le Bp
\]
for every $w\in V(H)$ and $a\in\cA$.
Here $D_t\le s_t^{-}$ follows from \eqref{eq:ratio-decay}.
The lower bound on $s_t^{-}$ above and $b=ps$ give a fixed constant $B=B(\theta,K)$.
Chernoff's inequality therefore gives
\[
 \Prb_t(Q_{w,a}>L_0),\ \Prb_t(M_w>L_0)\le e^{-\Omega(L_0)}
 \qquad\text{for every fixed }w\in V(H),\ a\in\cA.
\]
None of these three estimates uses the acceptance rule.

\subsection{Local selection bounds}\label{app:selections}
Fix $x\in V(F)$, and let
$U_x=\bigcup\{U_i:d_F(x,U_i)>0\}$ and $U_x^+=U_x\cup N_H(U_x)$.
Since $d(x)\le n$, we have $|U_x|\le n^2$ and $|U_x^+|\le2n^3$.
Let $\mathcal E_x$ be the event that $Q_{w,a}\le L_0$ for every
$w\in U_x^+$ and $a\in\cA$, and $M_w\le L_0$ for every $w\in U_x$.
The selection bounds just proved and a union bound over the at most $3n^4$
events $\{Q_{w,a}>L_0\}$ and $\{M_w>L_0\}$ give
$\Prb_t(\overline{\mathcal E_x})\le e^{-\Omega(L_0)}$, independently of $k$.

Fix a realization $\mathbf v=(v_{a,i})$ of the selections satisfying
$\mathcal E_x$.
For a pair $(a,i)$ with $v_{a,i}\in U_x$, at most $2L_0$ other
pairs either select $v_{a,i}$ or have label $a$ and select a neighbor
of $v_{a,i}$.
The activations remain independent Bernoulli random variables of mean $p$, so
\[
 p(1-2pL_0)\le\Prb_t(i\in J_a^0\mid\mathbf v)\le p
 \qquad\text{whenever }v_{a,i}\in U_x.
\]
Changing the activation of a pair selecting $w$ can affect the indicators
$\mathbf1_{\{i\in J_a^0\}}$ only for its own pair, pairs of the same
label selecting neighbors of $w$, and pairs selecting $w$.
Among pairs selecting in $U_x$, equal selections matter only when
$w\in U_x$, and adjacent selections only when $w\in N_H(U_x)$.
The bounds defining $\mathcal E_x$ therefore give at most
$1+2L_0\le3L_0$ affected indicators.

\subsection{Degree for one label}\label{app:one-label}
Fix $x\in V(F)$ and $a\in\cA$.  Write
$c_i=d_F(x,P_{a,i}^t)\le C$ for $i\in I_a^t$, and put
$d_a=\sum_{i\in I_a^t}c_i=d_F(x,P_a^t)$.
Define
\[
 Z_0=\sum_{i\in I_a^t}c_i\mathbf1_{\{i\notin J_a^0\}},\qquad
 W=\sum_{i\in I_a^t}c_iA_{a,i}\mathbf1_{\{v_{a,i}\in T^t\}}.
\]
For every $i\in J_a^0$, the set $P_{a,i}^t$ is discarded unless
$v_{a,i}\in T^t$.  Hence $d_F(x,P_a^{t+1})\le Z_0+W$.
If $d_a<(\log n)^{15}$, use
$D_{t+1}\ge D(1-p)^{T_*}=D\exp(-K/\theta+O(p))=\Omega(n)$:
the degree is then at most $d_a<D_{t+1}$.
Otherwise fix $\mathbf v$ satisfying $\mathcal E_x$.  Since $c_i>0$ implies
$U_i\subseteq U_x$, the preceding activation bounds give
\[
 (1-p)d_a\le\E_t(Z_0\mid\mathbf v)\le(1-p+\theta p/8)d_a.
\]
The variable $Z_0$ is $3CL_0$-Lipschitz and $1$-certifiable:
for any outcome with $Z_0\ge z$, where $z\ge1$ is an integer,
a minimal collection of its positive summands totaling at least $z$
has at most $z$ indices.  For each such index $i$, nonmembership in
$J_a^0$ is certified by fixing $A_{a,i}=0$ or by fixing the activation
variable of one other pair at one. In the latter case that pair selects
$v_{a,i}$ or has label $a$ and selects a neighbor of $v_{a,i}$.
Apply \cref{lem:talagrand} with $z=\theta pd_a/16$.
Since $Z_0\le d_a$, we have
$180CL_0\sqrt{\E_t(Z_0\mid\mathbf v)}\le180CL_0\sqrt{d_a}=o(pd_a)$.
The exponent is $\Omega(p^2d_a/L_0^2)\ge\Omega((\log n)^5)$.
After averaging over the selections and adding
$\Prb_t(\overline{\mathcal E_x})$,
\[
 \Prb_t\bigl(Z_0>(1-p+\theta p/4)d_a\bigr)\le e^{-\Omega(L_0)}.
\]
The independent summands of $W$ lie in $[0,C]$.  Since every part
contains at most $b$ vertices of $T^t$,
$\E_tW\le pb d_a/s_t^{-}\le Bp^2d_a$ and
$\operatorname{Var}_tW\le C\E_tW$.
For large $n$, $\E_tW\le\theta pd_a/8$; Bernstein with deviation
$\theta pd_a/8$ gives
$\Prb_t(W>\theta pd_a/4)\le e^{-\Omega(pd_a)}$.
Since $Z_0+W\le(1-p+\theta p/2)d_a\le D_{t+1}$ when both bounds hold,
a union bound proves \eqref{eq:C2} at $t+1$, with failure probability
$e^{-\Omega(L_0)}$ for this $(x,a)$.
The term $W$ accounts for the difference from~\cite[Claim~5.4]{CT2025}.

\subsection{Total degree over the labels}
For each $a\in\cA$, apply both vertex deletion rules of the
\hyperref[sec:iteration]{parallel iteration} to $P_a^t$.
Then discard $P_{a,i}^t$ for every active pair $(a,i)$, even if
$v_{a,i}$ was rejected. Denote the resulting set by $\widehat P_a^{t+1}$.
It depends only on the selections, activations, and extra deletion
variables for $a$.  The sets are therefore independent over $a$, satisfy
$\widehat P_a^{t+1}\subseteq P_a^{t+1}$, and retain each vertex of $P_a^t$
with probability at least $1-p-p_0$.
Write $h_j=(1-p-p_0-\delta p)^j$ for $0\le j\le T_*$.
For fixed $x\in V(F)$ and $d=d(x)>0$, the independent variables
$X_a=d_F(x,\widehat P_a^{t+1})\in[0,d]$ satisfy
$\E_t\sum_aX_a\ge(1-p-p_0)bh_td$ by \eqref{eq:C4}.
The margin above $bh_{t+1}d$ is $\delta pbh_td$.
Since $p_0\le p$ and $\delta\le1$,
$h_t\ge(1-3p)^{T_*}=\exp(-3K/\theta+O(p))=\Omega(1)$.
Together with $b=ps=\Theta(pn)$, Hoeffding gives
\[
 \Prb_t\left(\sum_aX_a<bh_{t+1}d\right)
 \le2e^{-2\delta^2p^2bh_t^2}=e^{-\Omega(p^3n)}.
\]
For $d=0$ the conclusion is automatic.  The inclusions give
\eqref{eq:C4}, without assuming independence of the actual sets.
This supplies the counterpart of~\cite[Claim~5.5]{CT2025}.

\subsection{Accepted neighbors}\label{app:accepted}
Fix $x\in V(F)$ with $d=d(x)\ge(\log n)^{15}$.
Let $X$ count pairs $(a,i)$ with $a\in\cA$, $i\in I_a^t$, and
$v_{a,i}\in N_F(x)$.
The corresponding indicators are independent Bernoulli random variables.
By \eqref{eq:C1}, \eqref{eq:C4} and $b/s=p$,
\[
 \E_tX\ge p\left(\frac{1-p-p_0-\delta p}{1-p_0+p^2}\right)^td
 \ge p q^td.
\]
Here $(1+\delta)p+p^2\le(1+2\delta)p(1-p_0+p^2)$ for large $n$,
since $p_0\le p=o(\delta)$.
Since $q\ge1-2p$, the earlier estimate for $(1-2p)^{T_*}$ gives
$q^t=\Omega(1)$.  Chernoff therefore gives
$X\ge(1-\delta/2)pq^td$ except with probability
$e^{-\Omega(pd)}$, proving the counterpart of~\cite[Claim~5.6]{CT2025}.

Fix $\mathbf v$ satisfying $\mathcal E_x$ and this bound on $X$.
Let $Y_0$ count pairs $(a,i)$ with $i\in J_a^0$ and
$v_{a,i}\in N_F(x)$.  They select distinct vertices, and
\begin{equation}
 \mu:=\E_t(Y_0\mid\mathbf v)\ge(1-\delta/2)pX
 \ge(1-\delta/2)^2p^2q^td=\Omega(p^2d),
 \label{eq:provisional-mean}
\end{equation}
since $2pL_0\le\delta/2$.
The variable $Y_0$ is $3L_0$-Lipschitz and $3L_0$-certifiable.
A contribution from $(a,i)$ is certified by its activation value
$A_{a,i}=1$ and the zero activation values of all other pairs that select
$v_{a,i}$ or have label $a$ and select a neighbor of $v_{a,i}$.
There are at most $2L_0$ such pairs.
Apply \cref{lem:talagrand} with $z=\delta\mu/4$.
Since $\mu=\Omega((\log n)^9)$, we have
$180L_0\sqrt{3L_0\mu}=o(\mu)$, and the exponent is
$\Omega(\mu/L_0^3)=\Omega((\log n)^3)$.
Thus $Y_0\ge(1-\delta/2)\mu$ except with conditional probability
$e^{-\Omega((\log n)^3)}$.  Averaging over selections and adding the
probabilities that $\mathcal E_x$ fails or
$X<(1-\delta/2)pq^td$ gives
\[
 Y_0\ge(1-\delta/2)^3p^2q^td
 \ge(1-2\delta)p^2q^td
\]
except with probability $e^{-\Omega(L_0)}$.
This lower bound on $Y_0$ corresponds to~\cite[Claim~5.7]{CT2025}.

Write $A=|N_F(x)\cap T^t|$.
If $A\ge(1-3\delta)p^2\sum_{j=0}^tq^jd$, the next instance of
\eqref{eq:C3} already holds.  Otherwise $A<(1-3\delta)p^2d/(1-q)<pd$.
Let $W_x$ count pairs $(a,i)$ with $a\in\cA$, $i\in I_a^t$,
$A_{a,i}=1$, and $v_{a,i}\in N_F(x)\cap T^t$.
The corresponding indicators are independent Bernoulli random variables, and
$\E_tW_x\le pbA/s_t^{-}\le Bp^3d$.
For $h=\delta p^2q^td=\Omega(p^2d)$, this mean is at most $h/2$,
so Chernoff gives $\Prb_t(W_x>h)\le e^{-\Omega(p^2d)}$.
If the vertex selected by a pair counted by $Y_0$ is rejected, it
lies in $T^t$. The pair is then counted by $W_x$.
Thus, with failure probability $e^{-\Omega(L_0)}$, at least
$(1-3\delta)p^2q^td$ new neighbors are accepted.
Adding these to the disjoint old neighbors and using \eqref{eq:C3}
at $t$ proves \eqref{eq:C3} at $t+1$ for this $x$.

\subsection{Dependencies and structural conditions}
For each $i\in[k]$, $B_i$ is a union of at most $b$ failures of
\eqref{eq:C1}, $|V_i|b$ failures of \eqref{eq:C2}, and $|V_i|$
failures of each of \eqref{eq:C3} and \eqref{eq:C4}, all at $t+1$.
Since these total $O(n^2)$, a union bound gives
$\Prb_t(B_i)\le e^{-\Omega((\log n)^2)}$ for every $i\in[k]$.
The vertex arguments included $x\in R$: they use only local degree,
$d(x)\le D\le n$, and \eqref{eq:C1}--\eqref{eq:C4}.

Assign selections and activations indexed by $(a,j)$, and the extra
deletion variables for vertices in $V_j$, to part $j$.
Deletions and acceptance in part $j$ depend only on variables in $j$
and its neighbors in the interaction graph $\Gamma$ of $F$;
$T^t$ is fixed.
Thus size estimates in $V_i$ use variables within distance one of $i$.
The other estimates concern neighbors of vertices in $V_i$, so use
variables within distance two.
The auxiliary events $\mathcal E_x$ only bound probabilities and are
not included in $B_i$.  This proves the locality assertion, corresponding
to~\cite[Lemma~5.8]{CT2025}.

Every accepted vertex lies outside $T^t$ and is selected by
exactly one active pair. Thus the partial ITs remain disjoint.
The vertices accepted for $a$ are pairwise nonadjacent by the
acceptance rule and have no neighbors in $T_a^t$ because they lie
in $P_a^t$. Their neighbors are deleted from $P_a^t$, and the
candidate sets in the parts they meet are discarded. Hence
$P_a^{t+1}$ is disjoint from and nonadjacent to $T_a^{t+1}$ for every
$a\in\cA$. This completes the proof.

\section{Proof of the partition lemma}\label[appendix]{app:partition}

Repeated halving reduces the local degree to at most the cube root of
the current part size.  A final finer partition reduces it to $11$.
This particular constant is not important.

\subsection{Halving and refinement}
\begin{lemma}\label[lemma]{lem:halving}
There is an absolute constant $D_{\min}$ such that the following holds.
Let $F$ have parts $U_1,\ldots,U_k$ of size $m$, maximum degree at most $D$, and
local degree at most $d$, where
\[
 D\ge D_{\min},\quad 1\le d\le D<m+1,\quad m\le3D,
 \quad d>(\log D)^4.
\]
Independently in each part, choose a uniform ordered partition
$U_i=U_i^0\disjunion U_i^1$ with sizes $\lfloor m/2\rfloor$ and
$\lceil m/2\rceil$.
Let $\mathcal E$ be the event that
\[
 d_F\left(v,\bigcup_jU_j^a\right)\le D/2+D^{2/3}+2,
 \qquad d_F(v,U_i^a)\le d/2+d^{2/3}+2
\]
for every $v\in V(F)$, every part index $i$, and every $a\in\{0,1\}$.
Then $\Prb(\mathcal E)>0$.
Moreover,
\begin{equation}
 \Prb(A\mid\mathcal E)\le e^{h/D}\Prb(A)
 \label{eq:halving-conditioning}
\end{equation}
for every integer $h\ge0$ and every event $A$ determined by the
partitions of at most $h$ parts.
\end{lemma}

\begin{proof}
For either side, its relative size is at most $1/2+1/(2m)$.
Fix $v$ and a side $a$.
Let $X_{v,a}=d_F(v,\bigcup_iU_i^a)$ and
$Y_{v,i,a}=d_F(v,U_i^a)$.
The random variables $Y_{v,i,a}$, $i\in[k]$, are independent and
hypergeometric, and $X_{v,a}=\sum_{i=1}^kY_{v,i,a}$.
To estimate them together, take $(Z,b)=(X_{v,a},D)$ or
$(Z,b)=(Y_{v,i,a},d)$.
In either case $\mu=\E Z\le b/2+b/(2m)<b/2+1$.
By \cref{lem:chernoff},
\begin{align*}
 \Prb(Z>b/2+b^{2/3}+2)
 &\le2\exp\left(-\frac{(b^{2/3}+1)^2}
                      {b+2+(2/3)(b^{2/3}+1)}\right)\\
 &\le2e^{-b^{1/3}/4}.
\end{align*}
Since $b\ge d>(\log D)^4$, this probability is at most $D^{-4}$ for
large $D_{\min}$.

Consider the bad events $\{X_{v,a}>D/2+D^{2/3}+2\}$ and
$\{Y_{v,i,a}>d/2+d^{2/3}+2\}$ for $v\in V(F)$, $i\in[k]$, and $a\in\{0,1\}$.
Treat the partition of one part as one independent variable.
The variable for $U_i$ can affect a degree failure at $w$ only if $w$
has a neighbor in $U_i$.
There are at most $\sum_{u\in U_i}d_F(u)\le mD\le3D^2$ such vertices.
For each $w$, it affects at most the two failures for $X_{w,a}$ and
the two failures for $Y_{w,i,a}$, one for each $a\in\{0,1\}$.
Thus one variable belongs to at most $12D^2$ bad events.
A total-degree event uses at most $D$ variables, and a local-degree
event uses one.  The dependency degree is at most $12D^3$.
Events involving an empty neighborhood can be omitted.

Give each bad event weight $x=(24D^3)^{-1}$.
For large $D$,
$x(1-x)^{12D^3}\ge e^{-1}/(24D^3)\ge D^{-4}$,
using $1-x\ge e^{-2x}$.
\Cref{lem:LLL} gives $\Prb(\mathcal E)>0$.
An event $A$ using at most $h$ part variables shares a variable with
at most $12hD^2$ bad events.  \Cref{lem:conditional-LLL} therefore gives
\[
 \Prb(A\mid\mathcal E)
 \le(1-x)^{-12hD^2}\Prb(A)
 \le e^{24hD^2x}\Prb(A)=e^{h/D}\Prb(A).
\]
\end{proof}

\begin{lemma}\label[lemma]{lem:refinement}
Fix $0<\eps\le1/2$ and an integer $N_*\ge1$.
For every sufficiently large $M$, there are integers $m_1,\ldots,m_q$
with $\sum_am_a=M$ and $N_*\le m_a\le2M^{1/3}$ for every $a\in[q]$,
for which the following holds.
Let $F$ have parts $U_1,\ldots,U_k$ of size $M$,
$\Delta(F)\le(1-\eps/2)M$, and $\ell(F)\le M^{1/3}$.
Choose uniform ordered partitions $U_i=\mathop{\disjunion}_{a=1}^qU_i^a$
of sizes $m_a$, independently over $i$.
Let $\mathcal E$ be the event that
\[
 d_F\left(v,\bigcup_jU_j^a\right)\le(1-\eps/4)m_a,
 \qquad d_F(v,U_i^a)\le11
\]
for every $v\in V(F)$, every part index $i$, and every $a\in[q]$.
Then $\Prb(\mathcal E)>0$.
Moreover,
\begin{equation}
 \Prb(A\mid\mathcal E)\le e^{h/M}\Prb(A)
 \label{eq:refinement-conditioning}
\end{equation}
for every integer $h\ge0$ and every event $A$ determined by the
partitions of at most $h$ parts.
The sizes $m_a$ depend only on $M$.
\end{lemma}

\begin{proof}
Take $q$ to be an integer nearest to $M^{2/3}$, and choose $m_a$ with
sum $M$ differing by at most one.
Then $q=(1+o(1))M^{2/3}$ and $m_a=(1+o(1))M^{1/3}$, uniformly in $a$.
In particular, $N_*\le m_a\le2M^{1/3}$ for large $M$.

For fixed $v,a$, the random variables $d_F(v,U_i^a)$, $i\in[k]$, are
independent and hypergeometric.
Their sum $X_{v,a}=d_F(v,\bigcup_iU_i^a)$ has mean at most
$(1-\eps/2)m_a$.
Chernoff's bound with deviation $\eps m_a/4$ gives
\[
 \Prb(X_{v,a}>(1-\eps/4)m_a)
 \le2\exp\left(-\frac{\eps^2m_a}{32(1+\eps/12)}\right)
 \le e^{-c_\eps m_a}.
\]
Here $c_\eps>0$ depends only on $\eps$.
Let $A_v$ be the event that $X_{v,a}>(1-\eps/4)m_a$ for some $a\in[q]$.
Then $\Prb(A_v)\le M^{-4}$, since $q=O(M^{2/3})$ and
$m_a=\Theta(M^{1/3})$.

For fixed $v,i$, write $d_i=d_F(v,U_i)\le M^{1/3}$.
Any specified $12$ vertices in $N_F(v)\cap U_i$ all lie in $U_i^a$
with probability $(m_a)_{12}/(M)_{12}\le(m_a/M)^{12}$.
A union bound over choices of neighbors and over $a$ shows that the
event $B_{v,i}=\{d_F(v,U_i^a)\ge12\text{ for some }a\in[q]\}$ satisfies
\[
 \Prb(B_{v,i})
 \le q\binom{d_i}{12}(2M^{-2/3})^{12}
 \le\frac{2^{12}}{12!}\,qM^{-4}=O(M^{-10/3}).
\]

Discard empty bad events and treat the partition of $U_i$ as one
independent variable.  It affects only $A_w$ and $B_{w,i}$ for vertices
$w$ with a neighbor in $U_i$.
There are at most $M\Delta(F)\le M^2$ such vertices, so each variable
belongs to at most $2M^2$ bad events.
An event $A_v$ uses at most $M$ variables, and $B_{v,i}$ uses one.
The dependency degree is at most $3M^3$.
Give each bad event weight $x=(6M^3)^{-1}$.
For large $M$, $x(1-x)^{3M^3}\ge e^{-1}/(6M^3)$, which exceeds every
bad-event probability.
\Cref{lem:LLL} gives $\Prb(\mathcal E)>0$.
An event using at most $h$ part variables shares a variable with at
most $2hM^2$ bad events.  Thus \cref{lem:conditional-LLL} gives
\[
 \Prb(A\mid\mathcal E)
 \le(1-x)^{-2hM^2}\Prb(A)
 \le e^{4hM^2x}\Prb(A)
 \le e^{h/M}\Prb(A).
\]
\end{proof}

\subsection{The distribution on partitions}
\begin{proof}[Proof of \cref{thm:partition}]
Choose $\gamma>0$ sufficiently small in terms of $\eps,N_*$, and then
choose $n_0$ sufficiently large in terms of $\eps,\gamma$.
Define $D_0=(1-\eps)n$, $d_0=\gamma n$, and
\[
 D_{l+1}=D_l/2+D_l^{2/3}+2,\qquad
 d_{l+1}=d_l/2+d_l^{2/3}+2\qquad(l\ge0).
\]
We stop halving at a part size of order $\gamma^{-4/3}$, where the
degree bounds will allow us to apply \cref{lem:refinement}.
Choose the integer $j\ge1$ satisfying $2^{j-1}<\gamma^{4/3}n\le2^j$, and put
$m_l=n/2^l$ for $0\le l\le j$.

We first specify the sizes of the successive partitions by a rooted tree,
with part size $m_\nu$ at each node $\nu$.
The root has size $n$.  A node $\nu$ at level $l<j$ has two children
of sizes $\lfloor m_\nu/2\rfloor$ and $\lceil m_\nu/2\rceil$.
A node at level $j$ has children with the sizes from \cref{lem:refinement};
these children are leaves.
A node $\nu$ represents one subpart of size $m_\nu$ from each original
part.  The graph at that node is induced by their union.
Each child represents the corresponding piece in every one of these subparts.
Let $\Lambda$ be the set of leaves and put $n_\lambda=m_\lambda$ for
$\lambda\in\Lambda$.
The tree and its sizes are fixed before vertices are assigned and do not
depend on $G$ or $k$.
After $l$ halvings, each node has an integer part size $M$ with
$|M-m_l|<1$.
Indeed, a child size differs from $M/2$ by at most $1/2$;
induction then gives an error less than one from $n/2^{l+1}$.

Suppose a node of level $l<j$ has maximum degree at most $D_l$ and
local degree at most $d_l$.
To apply \cref{lem:halving}, we first check that $D_l<M+1$.
For $x\ge1$, we have
$x/2+x^{2/3}+2\le(x^{1/3}+3)^3/2$.
Taking cube roots at each step of either recurrence and summing the
resulting geometric series gives
\begin{equation}
 x_l^{1/3}\le2^{-l/3}x_0^{1/3}+c_*,\qquad
 c_*:=\frac3{2^{1/3}-1},
 \quad x\in\{D,d\},\quad 0\le l\le j.
 \label{eq:root-bound}
\end{equation}
The initial values are at least one for large $n_0$.
For $l<j$, we have $m_l>\gamma^{-4/3}$, so
\[
 \frac{D_l^{1/3}}{m_l^{1/3}}
 \le(1-\eps)^{1/3}+c_*\gamma^{4/9}<1
 \qquad(0\le l<j)
\]
for sufficiently small $\gamma$.
Thus $D_l<m_l<M+1$.
The recurrence also gives $D_l\ge(1-\eps)m_l\ge m_l/2$.
Our choice of $\gamma$ also ensures
$(1-\eps)\gamma^{-4/3}\ge D_{\min}$, so
\[
 D_l>D_{\min},\qquad M<m_l+1\le2D_l+1\le3D_l
 \qquad(0\le l<j).
\]
To check the local-degree hypotheses, use $\gamma\le1-\eps$ and the
monotonicity of the recurrence to get $d_l\le D_l$.
Moreover, for $0\le l<j$,
\[
 d_l\ge\gamma m_l>m_l^{1/4}>(\log m_l)^4>(\log D_l)^4.
\]
The second inequality uses $m_l>\gamma^{-4/3}$; the third holds
throughout this range for small $\gamma$.
In particular $d_l\ge1$.
All hypotheses of \cref{lem:halving} now hold, and its conclusion gives
the degree bounds $D_{l+1},d_{l+1}$ at each child.
Starting with $G$, we can therefore carry out all $j$ halvings.

At level $j$, we need the hypotheses of \cref{lem:refinement}.
Put $m_*=m_j$.  The definition of $j$ gives
\begin{equation}
 (2\gamma^{4/3})^{-1}<m_*\le\gamma^{-4/3}.
 \label{eq:halving-size}
\end{equation}
Let $M_0$ be the threshold in \cref{lem:refinement} for $\eps,N_*$.
For sufficiently small $\gamma$, each node of this level has
$M>m_*-1\ge M_0$.
To bound its maximum degree, apply \eqref{eq:root-bound}:
\[
 \frac{D_j^{1/3}}{m_*^{1/3}}
 \le(1-\eps)^{1/3}+c_*m_*^{-1/3}
 \le(1-\eps/2)^{1/3}(1-1/m_*)^{1/3}.
\]
The last inequality holds for small $\gamma$, because $m_*\to\infty$
and $(1-\eps)^{1/3}<(1-\eps/2)^{1/3}$.
For its local degree, \eqref{eq:root-bound} and~\eqref{eq:halving-size} give
\begin{align*}
 \frac{d_j^{1/3}}{m_*^{1/9}}
 &\le\gamma^{1/3}m_*^{2/9}+c_*m_*^{-1/9}\\
 &\le\gamma^{1/27}+c_*(2\gamma^{4/3})^{1/9}
 \le(1-1/m_*)^{1/9}.
\end{align*}
The last inequality holds for small $\gamma$, since its two sides
tend to zero and one, respectively.  Taking powers yields
\begin{equation}
 \begin{split}
 D_j&\le(1-\eps/2)(m_*-1)\le(1-\eps/2)M,\\
 d_j&\le(m_*-1)^{1/3}\le M^{1/3}.
 \end{split}
 \label{eq:halving-final}
\end{equation}
Thus \cref{lem:refinement} applies at every node of level $j$.
Every final subpart has size at least $N_*$, and each graph
$G_\lambda=G[\bigcup_iV_i^\lambda]$ has the required degree bounds.
Choose an integer $B\ge\gamma^{-4/3}$.
By \eqref{eq:halving-size}, each size before refinement is an integer
less than $\gamma^{-4/3}+1$, and hence at most $B$.
The final sizes $n_\lambda$ are therefore in $[N_*,B]$.
They sum to $n$, since every operation is a partition.

Process the internal nodes in a fixed order with each parent before
its children.
At each node $\nu$, choose independent uniform ordered partitions of its
$k$ subparts into pieces indexed by the children $\omega$, of sizes $m_\omega$,
and condition their joint distribution on the degree event $\mathcal E_\nu$
from \cref{lem:halving} if its level
is less than $j$, or from \cref{lem:refinement} if its level is $j$.
The preceding degree checks give $\Prb(\mathcal E_\nu)>0$ for every
choice of earlier partitions produced by this construction.
Thus every partition in this distribution satisfies the stated size
and degree bounds.

To prove \eqref{eq:partition-spread}, fix distinct vertices
$v_1,\ldots,v_t$ and leaves $\lambda_1,\ldots,\lambda_t\in\Lambda$.
Write $v_h\in V_{i_h}$ for $h\in[t]$.
For each node $\nu$ and $i\in[k]$, let $t_{i,\nu}$ count the indices
$h\in[t]$ such that $i_h=i$ and the path from the root to $\lambda_h$
contains $\nu$.
If $t_{i,\nu}>m_\nu$ for some $i,\nu$, the event in
\eqref{eq:partition-spread} is impossible.  Assume otherwise.
At an internal node $\nu$, fix any realization of the preceding partitions
consistent with these paths.
Let $A_\nu$ be the event that each $v_h$ whose path contains $\nu$
enters the child on that path.
Under the unconditioned uniform partitions at $\nu$,
\[
 a_\nu:=\Prb(A_\nu)=\prod_i
 \frac{\prod_{\omega\text{ child of }\nu}(m_\omega)_{t_{i,\omega}}}
      {(m_\nu)_{t_{i,\nu}}}.
\]
This formula follows by counting injections of these vertices
into the positions of a uniform ordered partition.
It depends only on $m_\nu,m_\omega,t_{i,\nu},t_{i,\omega}$,
so it is the same for every such realization.

Put $t_\nu=\sum_it_{i,\nu}$.
The event $A_\nu$ involves at most $t_\nu$ part variables.
By \eqref{eq:halving-conditioning},
$\Prb(A_\nu\mid\mathcal E_\nu)\le e^{t_\nu/D_l}a_\nu$ at a halving
node of level $l$.
At a final refinement,
$\Prb(A_\nu\mid\mathcal E_\nu)\le e^{t_\nu/m_\nu}a_\nu$ by
\eqref{eq:refinement-conditioning}.
These bounds are uniform in the fixed preceding partitions, so the
chain rule bounds the required probability by their product.

At each level, each fixed vertex contributes to exactly one $t_\nu$,
so the sum of the $t_\nu$ is $t$, independently of $k$.
Using $D_l\ge(1-\eps)n/2^l$ and $m_\nu\ge m_*-1$ at the refinements,
the total exponent is at most
\begin{align*}
 t\sum_{l<j}\frac1{D_l}+\frac{t}{m_*-1}
 &\le t\left(\frac{2^j-1}{(1-\eps)n}+\frac1{m_*-1}\right)\\
 &\le t\left(\frac2{m_*}+\frac1{m_*-1}\right)\le2t.
\end{align*}
Here we used $\eps\le1/2$ and $m_*\ge2$; the latter follows from
\eqref{eq:halving-size} for small $\gamma$.
In the product of the $a_\nu$, the numerator for each nonfinal subpart
cancels its denominator at the next operation.
Put $t_i=|\{h\in[t]:i_h=i\}|$.
We obtain
\begin{equation}
 \Prb\bigl(v_h\in V_{i_h}^{\lambda_h}\text{ for all }h\in[t]\bigr)
 \le e^{2t}\prod_i
   \frac{\prod_\lambda(n_\lambda)_{t_{i,\lambda}}}{(n)_{t_i}}.
 \label{eq:partition-product}
\end{equation}
Each numerator is at most $B^{t_i}$.
For $0\le a\le n$, the decreasing sequence
$\log n,\log(n-1),\ldots,\log1$ gives
$\log((n)_a)\ge(a/n)\log(n!)$.
The integral of $\log x$ on $[1,n]$ gives
$\log(n!)\ge n\log n-n$.
Thus $(n)_a\ge(n/e)^a$.
Using $\sum_it_i=t$ in \eqref{eq:partition-product}, we get
$(e^3B/n)^t$ as an upper bound.
Taking $A=e^3B$ proves \eqref{eq:partition-spread}.
\end{proof}

\end{document}